\pdfoutput=1
\documentclass[11pt,a4paper]{article}
\usepackage[utf8]{inputenc}
\usepackage[T1]{fontenc}
\usepackage{amsmath,amssymb,amsthm,mathtools}
\usepackage{wasysym}
\usepackage{bm}
\usepackage[margin=3cm]{geometry}
\usepackage{microtype}
\usepackage{tikz}
\usetikzlibrary{patterns.meta}
\usepackage{graphicx}
\usepackage{booktabs}
\usepackage{enumitem}
\usepackage{xcolor}
\usepackage[colorlinks=true,linkcolor=blue!50!black,citecolor=green!40!black,urlcolor=blue!50!black]{hyperref}

\newtheorem{theorem}{Theorem}[section]
\newtheorem{proposition}[theorem]{Proposition}
\newtheorem{lemma}[theorem]{Lemma}

\theoremstyle{definition}
\newtheorem{definition}[theorem]{Definition}

\theoremstyle{remark}

\newcommand{\R}{\mathbf{R}}
\newcommand{\F}{\mathcal{F}}
\newcommand{\X}{\mathcal{X}} 
\newcommand{\Gc}{\mathcal{G}}
\newcommand{\one}{\bm{1}}
\newcommand{\Hc}{\mathcal{H}}
\newcommand{\x}{\bm{x}}
\newcommand{\y}{\bm{y}}

\definecolor{figblue}{HTML}{2A7FEC}
\definecolor{figplum}{HTML}{9C4F95}
\definecolor{figplumtint}{HTML}{D7B9D5}
\DeclareRobustCommand{\keyFone}{\tikz[baseline=-0.6ex]{%
  \draw[figplumtint,line width=1.3mm,line cap=round] (0.65mm,0) -- (5.35mm,0);}}
\DeclareRobustCommand{\keyGammaone}{\tikz[baseline=-0.6ex]{%
  \draw[line width=0.3mm] (0.5mm,0) -- (5.5mm,0);
  \foreach \u in {0.5,3,5.5} \fill (\u mm,0) circle (0.5mm);}}
\DeclareRobustCommand{\keyF}{\tikz[baseline=-0.6ex]{%
  \fill[figplumtint,line join=round,draw=figplumtint,line width=0.6mm] (3.2mm,-0.9mm) -- (8.2mm,-0.9mm) -- (5.7mm,1.3mm) -- cycle;
  \draw[figplumtint,line width=1.3mm,line cap=round] (0.65mm,-0.55mm) -- (4mm,-0.55mm);}}
\DeclareRobustCommand{\keyGamma}{\tikz[baseline=-0.6ex]{%
  \path[pattern={Lines[angle=-60,distance=0.7mm,line width=0.1mm]}] (3.2mm,-0.9mm) -- (8.2mm,-0.9mm) -- (5.7mm,1.3mm) -- cycle;
  \draw[line width=0.3mm,line join=round] (0.5mm,-0.9mm) -- (8.2mm,-0.9mm) -- (5.7mm,1.3mm) -- (3.2mm,-0.9mm);
  \foreach \p in {(0.5mm,-0.9mm),(3.2mm,-0.9mm),(8.2mm,-0.9mm),(5.7mm,1.3mm)} \fill \p circle (0.5mm);}}
\DeclareMathOperator{\ind}{ind}
\DeclareMathOperator{\sd}{sd}
\DeclareMathOperator{\conv}{conv}
\DeclareMathOperator{\bary}{bar}
\DeclareSymbolFont{lasy}{U}{lasy}{m}{n}
\DeclareMathSymbol{\crossp}{\mathord}{lasy}{"33}

\title{The centered $\ell_1$ min--max spectrum of a graph}
\author{Jos\'e Fern\'andez Goycoolea\\[2pt]{\small Departamento de Matem\'atica y F\'isica, Universidad de Magallanes, Punta Arenas, Chile}}
\date{}

\begin{document}
\maketitle

\begin{abstract}
Andrade and Dahl introduced the $\ell_1$-Fiedler value $b(G)$ of a graph $G$, an $\ell_1$ analogue of the algebraic connectivity: the least total length of the edges when the vertices are placed on a line at heights that sum to zero and whose absolute values sum to one. We fill the gap between $b(G)$ and the corresponding maximum $B(G)$ with a min--max principle based on the $\mathbf{Z}_2$-index, which gives the centered $\ell_1$ spectrum $b(G)=b_2\le\dots\le b_n=B(G)$. We prove that each min--max is attained and that every value is an average of two cut ratios. Like $b(G)$, the values $b_3$ and $b_4$ are NP-hard to compute, $b_3$ even on connected graphs, whereas $B(G)$ is easy. We compute the spectrum of complete graphs, stars and all graphs on at most four vertices. We also show that, for every graph, the centered $\ell_1$ spectrum interlaces with the min--max values of the unnormalized $1$-Laplacian.
\end{abstract}

Take the cycle $C_4$ with vertices $1,2,3,4$ and draw it on a vertical line: a \emph{drawing} is a vector $\x\in\R^4$, where $x_v$ is the height of vertex~$v$. We consider only drawings that are centered, $\sum_v x_v=0$, and have total spread one, $\sum_v|x_v|=1$, and we charge each drawing the total length of its edges, $f(\x)=\sum_{uv\in E}|x_u-x_v|$.

A cheapest drawing splits the cycle into two halves, for example with $1,2$ at height $\tfrac14$ and $3,4$ at height $-\tfrac14$. Only the edges $23$ and $41$ have positive length, and $f(\x)=1$. Turning it upside down by $\x\mapsto-\x$ gives another cheapest drawing.

Now try to turn the drawing upside down continuously, moving from the initial drawing $\x=(\tfrac14,\tfrac14,-\tfrac14,-\tfrac14)$ to $-\x$ in $\R^4$, always through centered drawings of spread one. How cheap can the most expensive drawing along the way be?

\begin{figure}[h]
  \centering
  \includegraphics[page=1]{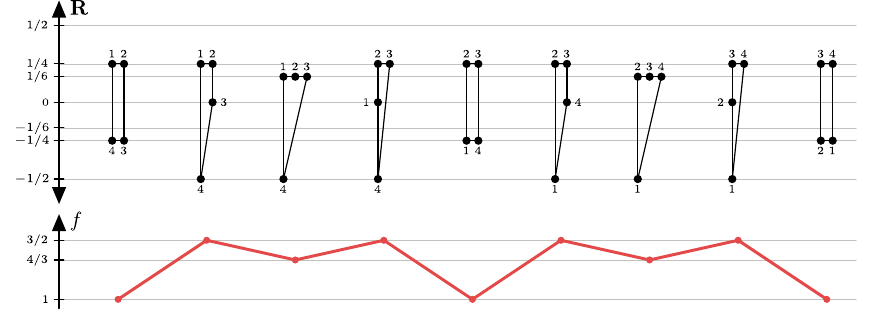}
  \caption{Flipping a drawing of $C_4$ through drawings of cost at most $3/2$.}
  \label{fig:C4_flip}
\end{figure}

One way is to rotate the two levels around the cycle, one vertex at a time: vertex~$3$ climbs to height $0$ (while at the same time vertex~$4$ has to compensate) and then up to the upper level, then vertex~$1$ descends through $0$ to the lower level, and so on. After two such steps the upper level is $3,4$ and the drawing has been flipped. The worst moments are drawings with one vertex at height $0$, such as $(\tfrac14,\tfrac14,0,-\tfrac12)$, which cost $\tfrac32$. Figure~\ref{fig:C4_flip} shows the drawings at some stages of the flip, and the cost along the way.

Can one do better? No: as we will see later, every way of turning $\x$ upside down passes through a drawing of cost at least $\tfrac32$. In the language of this paper, $1$ and $\tfrac32$ are the first two values $b_2(C_4)$ and $b_3(C_4)$ of the $\ell_1$ spectrum of~$C_4$. The third and last value is $b_4(C_4)=2$, the cost of the most expensive drawing: $\Bowtie$.

\section{Introduction}\label{sec:intro}

The use of linear algebra to understand the structure of a graph $G=(V,E)$ has a long history: eigenvalues and eigenvectors of matrices associated with the graph, most notably its adjacency and Laplacian matrices, encode properties such as connectivity, expansion and colorability \cite{Chu97,BH12,Moh89}. A landmark is Fiedler's observation \cite{Fie73} that the second smallest eigenvalue $\lambda_2$ of the Laplacian matrix, which he called the algebraic connectivity, is positive exactly when the graph is connected and measures how well connected it is. Eigenvectors can also be read as drawings, placing each vertex at a point of the line or of a low-dimensional space; this point of view goes back to Hall \cite{Hal70}, and it is the one we adopt here.

Recently, Andrade and Dahl \cite{AD24} proposed a combinatorial version of Fiedler's theory, in which drawings are measured in the $\ell_1$ norm instead of the Euclidean one. They define the \emph{$\ell_1$-Fiedler value} $b(G)$ by analogy to the variational description of the algebraic connectivity, replacing the Euclidean normalization $\sum_v x_v^2=1$ by $\sum_v|x_v|=1$ and the energy of a drawing by the total length of its edges. The corresponding maximization problem, with value denoted $B(G)$, was studied in \cite{FHHHS26}. In this analogy, $b(G)$ and $B(G)$ play the roles of the second smallest and the largest eigenvalue, $\lambda_2$ and $\lambda_n$, so we also write $b_2=b(G)$ and $b_n=B(G)$, and summarize the analogy in the following table:
\[
\begin{array}{c||c|c}
 & \text{Minimization} & \text{Maximization}\\ \hline\hline
 \rule[-7ex]{0pt}{11ex}\ell_2 \text{ problem} &
 \displaystyle \lambda_2=\min_{\substack{\x\in\R^V\\ \sum_v x_v=0\\ \sum_v x_v^2=1}}\ \sum_{uv\in E}(x_u-x_v)^2
 &
 \displaystyle \lambda_n=\max_{\substack{\x\in\R^V\\ \sum_v x_v=0\\ \sum_v x_v^2=1}}\ \sum_{uv\in E}(x_u-x_v)^2
 \\\hline
 \rule[-7ex]{0pt}{11ex}\ell_1\text{ problem}&
 \displaystyle b_2=\min_{\substack{\x\in\R^V\\ \sum_v x_v=0\\ \sum_v |x_v|=1}}\ \sum_{uv\in E}|x_u-x_v|
 &
 \displaystyle b_n=\max_{\substack{\x\in\R^V\\ \sum_v x_v=0\\ \sum_v |x_v|=1}}\ \sum_{uv\in E}|x_u-x_v|
\end{array}
\]
On the Euclidean side these two values are the ends of the sequence $0\le\lambda_2\le\lambda_3\le\dots\le\lambda_n$, and the Courant--Fischer theorem \cite{HJ13} describes all of them by a single min--max principle: restricted to centered drawings,
\begin{equation}\label{eq:CF}
  \lambda_k=\min_{U}\ \max_{\x\in U}\ \sum_{uv\in E}(x_u-x_v)^2,
\end{equation}
where $U$ ranges over the unit spheres $\{\x\in W:\sum_v x_v^2=1\}$ of the $(k-1)$-dimensional subspaces $W$ of $\{\x:\sum_v x_v=0\}$. The natural question is then: what, on the $\ell_1$ side of the analogy, comes in between $b_2$ and $b_n$?

Spheres do have a natural analogue in the $\ell_1$ setting: the shells of cross-polytopes. The difficulty is the dimension. In the Courant--Fischer theorem the spheres come from linear subspaces, and their dimension is what indexes the eigenvalues; but in the $\ell_1$ problem the sets that attain the min--max need not be linear. What replaces the notion of dimension in our definition is the $\mathbf{Z}_2$-index of a symmetric set, in the sense of Matou\v{s}ek's book \cite{Mat03}: it is defined for any closed set of drawings that is symmetric under $\x\mapsto-\x$, and by the Borsuk--Ulam theorem it equals $d$ on a $d$-dimensional sphere. Replacing the spheres $U$ in \eqref{eq:CF} by closed symmetric sets $\X$ of centered drawings of spread one and index at least $k-2$, we define
\[
  b_k(G)=\min_{\X}\ \max_{\x\in\X}f(\x).
\]
The resulting sequence $0\le b_2\le b_3\le\dots\le b_n$, which we call the \emph{centered $\ell_1$ spectrum} of $G$, or simply its \emph{$\ell_1$ spectrum}, is the subject of this paper.

\subsection{Our contribution}\label{ssec:contribution}

We define the centered $\ell_1$ spectrum in Section~\ref{sec:spectrum}, and check that its values form a nondecreasing sequence from $b(G)$ to $B(G)$. Our results are the following.
\begin{itemize}[itemsep=0pt]
  \item A finite model of the spectrum (Theorem~\ref{thm:finite}): $b_k$ is the least $t$ for which the drawings of cost at most $t$ form a set of index at least $k-2$, and this set has the same index as a finite simplicial complex, built from the two-level drawings, those with only two nonzero heights, of cost at most $t$. In particular, the minimum in the definition is attained, and every $b_k$ is the cost of a two-level drawing.
  \item A direct description of $b_3$: the least $t$ for which some drawing can be turned upside down, as in the opening, through drawings of cost at most $t$ (Proposition~\ref{prop:flips}).
  \item NP-hardness of $b_3$ and $b_4$ (Theorems~\ref{thm:hard} and~\ref{thm:hard4}), and of $b_3$ on connected graphs (Theorem~\ref{thm:hard-connected}). Before, $b_2$ was known to be NP-hard~\cite{AD24}, and $b_n$ to be easy~\cite{FHHHS26}.
  \item The whole spectrum of every graph on at most four vertices (Table~\ref{tab:small}), of complete graphs and of stars (Theorems~\ref{thm:Kn} and~\ref{thm:star}), and the third value of cycles (Theorem~\ref{thm:cycle-b3}).
  \item The interlacing $c_{k-1}\le b_k\le c_k$ with the uncentered spectrum, the min--max values of the unnormalized $1$-Laplacian (Theorem~\ref{thm:interlace}).
\end{itemize}
As a construction, the definition is classical: the Krasnoselskii genus of a symmetric set is its index plus one, so $b_k$ is a Lusternik--Schnirelmann value of the even function $f$ on the sphere of centered drawings of spread one~\cite{Kra64}, like the variational eigenvalues of nonlinear spectral graph theory~\cite[Sec.~3.2]{DTZ25}. We use none of the general theory: since $f$ is piecewise linear, the finite model takes the place of the deformation lemma, and the tools stay elementary, in the spirit of Matou\v{s}ek's beautiful book~\cite{Mat03}.

\subsection{Related work}\label{ssec:related}

The closest relatives of the centered $\ell_1$ spectrum we introduce here are the min--max values of the $1$-Laplacian. Chang~\cite{Cha16} defined them by the same Lusternik--Schnirelmann min--max, but over the whole $\ell_1$ sphere with degree weights, $\sum_v d_v|x_v|=1$, and without centering. Chang showed that the second of them is the Cheeger constant of a connected graph, and computed the eigenvalues of the $1$-Laplacian for paths, cycles and complete graphs. Not every eigenvalue of the $1$-Laplacian is a min--max value~\cite{CSZ17}, and Zhang~\cite{Zha25} relates several kinds of min--max values to homological eigenvalues. The version without degree weights, which is the one we compare with, was considered by Borba, Richter and Schwerdtfeger~\cite{BRS17}, who showed that its second value is the isoperimetric number. For the $p$-Laplacian, min--max values defined with the genus have been studied together with higher-order Cheeger inequalities~\cite{TH18}; see the survey~\cite{DTZ25} for these and many other results.

The main difference with our setting is where the centering comes from. Chang's min--max is not centered by definition; instead, every eigenvector with a nonzero eigenvalue turns out to have $0$ as a weighted median~\cite{Cha16}. The same median appears in the $\ell_1$ relaxations of balanced cuts used for spectral clustering, where subtracting the median makes the minimum equal to the Cheeger constant~\cite{BH09,HB10,SB10}. We center at the mean from the start, as Andrade and Dahl do for $b(G)$, and this is what makes their Fiedler theory combinatorial: the minimum is then $\frac n2$ times the uniform sparsest cut instead~\cite{AD24}. Section~\ref{sec:comparison} compares the two settings in detail.

Besides~\cite{AD24,FHHHS26}, which we use throughout, work on combinatorial Fiedler theory includes the structural and extremal results of Kannan and Roy for $b(G)$, among them a Nordhaus--Gaddum inequality and the trees with the largest and smallest values~\cite{KR26}, and their study of the $\ell_\infty$ analogue of the algebraic connectivity proposed in~\cite{AD24}, which they show to be the number of vertices divided by the largest transmission~\cite{KRinf}. In the continuum, $b(G)$ corresponds to the sharp $L^1$ Poincar\'e inequality for functions of mean zero, whose best constant is also given by an optimal cut~\cite{Cia89,Ste13}. In graph signal processing, an $\ell_1$ Fourier basis has been defined by minimizing the total length of the edges repeatedly, each time orthogonally to the vectors already found and with the Euclidean normalization~\cite{YQHH21}. As far as we know, the centered values in between $b(G)$ and $B(G)$ have not been studied before.

The finite model of Theorem~\ref{thm:finite} is the centered counterpart of Zhang's description of Chang's min--max values through subcomplexes of an order complex~\cite{Zha25}, an approach that goes back to the work of Jost and Zhang on Lov\'asz extensions and Morse theory~\cite{JZ24}. A critical point theory for Lipschitz functions on polytopes, motivated by the $1$-Laplacian, is developed in~\cite{CSZZ21}.

\section{Preliminaries}\label{sec:prelim}

Throughout,\label{nt:G} $G=(V,E)$ is a finite simple graph with $n=|V|\ge2$ vertices, not necessarily connected. This section collects the three ingredients of the definition of the $\ell_1$ spectrum: drawings and their cost, the sphere $\F$ of unit centered drawings and its combinatorial structure, and the $\mathbf{Z}_2$-index. Most of the material on drawings and on $\F$ comes from \cite{AD24,FHHHS26}, and the facts on the index from \cite{Mat03}.

\subsection{Drawings and their cost}\label{ssec:drawings}

A \emph{drawing}\label{nt:drawing} of $G$ is a vector $\x\in\R^V$. Formally it is a function $\x\colon V\to\R$, but we rarely think of it that way; instead we picture it either as a single point of $\R^V\cong\R^n$, or as a placement of the vertices on a vertical copy of $\R$, with each vertex $v$ at height $x_v$. The \emph{cost}\label{nt:cost} of a drawing $\x$ is the total length of its edges,
\[
  f(\x)\coloneqq\sum_{uv\in E}|x_u-x_v|.
\]
The cost $f\colon\R^V\to\R_{\geq0}$ is convex, piecewise linear, positively homogeneous, $f(\alpha\x)=\alpha f(\x)$ if $\alpha>0$, and it does not change if the drawing is translated, $f(\x+c\one)=f(\x)$, or turned upside down, $f(-\x)=f(\x)$.

A drawing $\x$ is \emph{centered} if $\sum_v x_v=0$, and its \emph{spread} is $\|\x\|_1=\sum_v|x_v|$. We write\label{nt:H} $\Hc\coloneqq\{\x\in\R^V:\sum_v x_v=0\}$ for the hyperplane of centered drawings and\label{nt:F} 
\[
  \F\coloneqq\{\x\in\Hc:\|\x\|_1=1\}
\]
for the set of centered drawings of spread one, the \emph{feasible set}. In this notation,\label{nt:bB} the $\ell_1$-Fiedler value of \cite{AD24} and its maximization counterpart from \cite{FHHHS26} are 
\[
  b(G)=\min_{\x\in\F}f(\x)
  \qquad\text{and}\qquad
  B(G)=\max_{\x\in\F}f(\x).
\]
Note that $\F$ depends only on $n$: the graph enters only through the cost~$f$. In these terms, a continuous motion of the vertices that keeps the drawing centered and of spread one is a path in $\F$, and turning a drawing upside down is the antipodal map $\x\mapsto-\x$ of $\F$. The puzzle in the opening asks for a path in $\F$ from $\x$ to $-\x$ along which $f$ stays small.

\subsection{The geometric and simplicial view}\label{ssec:shells}

The feasible set $\F$ is a polytopal complex: it is the boundary of a polytope, and so it is made of finitely many polytopes, its faces, any two of which meet in a common face \cite{Zie95}. We describe its faces, and subdivide $\F$ into simplices on which the cost $f$ is linear, for any $G$.

For $S\subset V$\footnote{We write $A\subset B$ for inclusion, allowing $A=B$, and $A\varsubsetneq B$ for strict inclusion.}\label{nt:sigma} we let $\sigma_S\coloneqq\conv\{\bm e_v:v\in S\}$, where the $\bm e_v$ are the standard basis vectors of $\R^V$; so $\sigma\coloneqq\sigma_V$ is the standard $(n-1)$-simplex, and the $\sigma_S$ are its faces. Now let $\x\in\F$, and let $P$ and $N$ be the sets of vertices $v\in V$ at which $x_v>0$ and $x_v<0$, respectively. Since $\sum_v x_v=0$ and $\sum_v|x_v|=1$, we have \cite[Lemma~2.1]{AD24}
\begin{equation}\label{eq:halves}
  \sum_{u\in P}x_u=\sum_{v\in N}|x_v|=\tfrac12.
\end{equation}
So the vector $\bm p$ that agrees with $2\x$ on $P$ and vanishes elsewhere lies in $\sigma_P$, the vector $\bm q$ that agrees with $-2\x$ on $N$ and vanishes elsewhere lies in $\sigma_N$, and $\x=\tfrac12(\bm p-\bm q)$. Conversely, for any $\bm p,\bm q\in\sigma$ the drawing $\tfrac12(\bm p-\bm q)$ is centered and has spread at most one, with equality exactly when $\bm p$ and $\bm q$ have disjoint supports. Therefore $\F$ is the boundary, relative to $\Hc$, of the polytope that we can describe as half the Minkowski difference of $\sigma$ with itself \cite[Lemma~3]{FHHHS26},
\[
  \tfrac12(\sigma-\sigma)=\conv\{\tfrac12(\bm e_u-\bm e_v):u,v\in V,\ u\ne v\}=\{\x\in\Hc:\|\x\|_1\le1\}.
\]

Thus $\F$ is the union of the sets $\tfrac12(\sigma_P-\sigma_N)$ over disjoint nonempty $P,N\subset V$, and the polytope $\tfrac12(\sigma-\sigma)$ is the $(n-1)$-dimensional cuboctahedron of Doehlert and Klee \cite{DK72}; up to the factor $\tfrac12$, it is also the root polytope of type $A_{n-1}$ \cite{Cho99,ABHPS11}. For $n=3$ it is a hexagon, and for $n=4$ it is the usual cuboctahedron. Our feasible set $\F$ is the \emph{cuboctahedron shell}; it is topologically a sphere of dimension $n-2$. In the notation of \cite{Mat03}, $\F=\crossp^{n-1}\cap\Hc$, where $\crossp^{n-1}$, the \emph{cross-polytope shell}\label{nt:crossp}, is the set of all drawings of spread one.

An \emph{ordered quasi-bipartition}\label{nt:PN} of $V$ is a pair $(P,N)$ of disjoint nonempty subsets of $V$ whose union need not be all of $V$. For each of them we let\label{nt:face}
\[
  F_{P,N}\coloneqq\tfrac12(\sigma_P-\sigma_N)=\{\x\in\F:x_v>0\Rightarrow v\in P,\ x_v<0\Rightarrow v\in N\},
\]
the feasible drawings whose positive vertices are in $P$ and whose negative vertices are in $N$ (the equality is the argument above). These sets are the nonempty faces of $\F$. Indeed, every $\x\in\tfrac12(\sigma-\sigma)$ satisfies
\[
  \sum_{u\in P}x_u-\sum_{v\in N}x_v\le\|\x\|_1\le1,
\]
with equality exactly on $F_{P,N}$, so $F_{P,N}$ is a face of $\F$. Its relative interior consists of the drawings that are positive exactly on $P$ and negative exactly on $N$, and since these relative interiors cover $\F$, there are no other faces.

We write $\Gamma$ for the poset of ordered quasi-bipartitions of $V$, ordered by $(P,N)\preceq(P',N')$ if $P\subset P'$ and $N\subset N'$. By the description of the faces by signs, $F_{P,N}\subset F_{P',N'}$ exactly when $(P,N)\preceq(P',N')$, so the poset $\Gamma$ can be identified with the poset of nonempty faces of $\F$. The face $F_{P,N}$ has dimension $|P|+|N|-2$, and turning drawings upside down acts on faces by $(P,N)\mapsto(N,P)$. In particular, $\F$ has $|\Gamma|=3^n-2^{n+1}+1$ nonempty faces, and its facets are the $F_{P,V\setminus P}$.

Since $\sigma_P$ and $\sigma_N$ lie in complementary coordinate subspaces, the barycenter of the face\label{nt:g} $F_{P,N}$ is
\[
  \bm g_{P,N}\coloneqq\bary(F_{P,N})=\tfrac12\bigl(\bary(\sigma_P)-\bary(\sigma_N)\bigr)=\frac{\one_P}{2|P|}-\frac{\one_N}{2|N|},
\]
the drawing that places the vertices of $P$ at height $1/(2|P|)$, those of $N$ at height $-1/(2|N|)$, and the rest at $0$; here $\one_S$\label{nt:one} is the indicator vector of $S\subset V$.

We call these the \emph{two-level drawings}, and write $\Gc$ for their set. By~\eqref{eq:halves}, they are exactly the feasible drawings with exactly two nonzero heights, and they are in one-to-one correspondence with $\Gamma$ \cite[Prop.~1]{FHHHS26}.

\begin{figure}[ht]
  \centering
  \includegraphics[page=2]{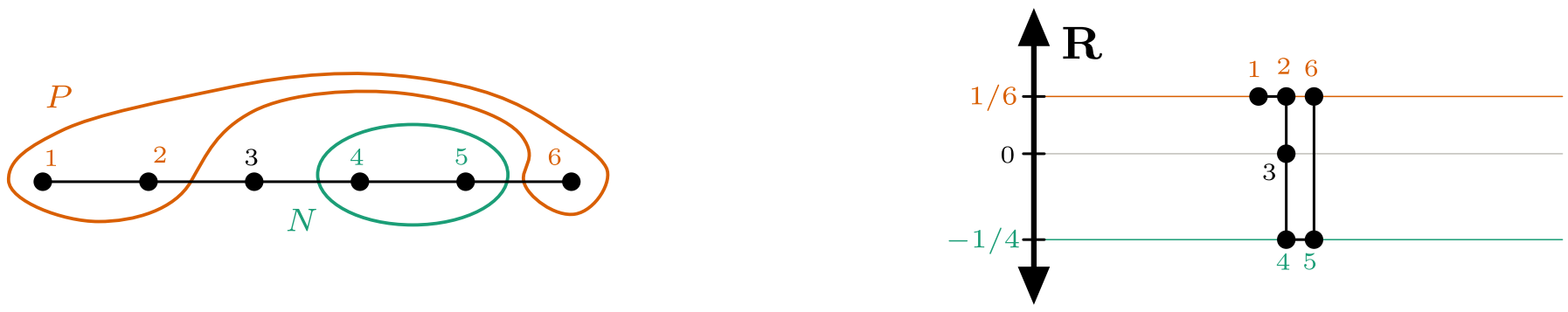}
  \caption{The pair $(P,N)=(\{1,2,6\},\{4,5\})$ of $P_6$ and its two-level drawing $\bm g_{P,N}$, of cost $f(P,N)=\frac12\bigl(\xi(P)+\xi(N)\bigr)=\frac12\bigl(\frac23+\frac22\bigr)=\frac56$, the sum $\frac2{12}+\frac3{12}+\frac5{12}$ of its edge lengths.}
  \label{fig:twolevel}
\end{figure}

The cost of a two-level drawing depends only on the cuts of $P$ and $N$. For $\varnothing\ne S\varsubsetneq V$,\label{nt:cut} let $\delta(S)$ be the set of edges with exactly one end in $S$, and let $\xi(S)=|\delta(S)|/|S|$. An edge of $\delta(P)$ gains length $1/(2|P|)$ from its end in $P$, an edge of $\delta(N)$ gains $1/(2|N|)$ from its end in $N$, and no other edge has positive length, so
\[
  f(\bm g_{P,N})=\tfrac12\bigl(\xi(P)+\xi(N)\bigr),
\]
and we simply write $f(P,N)$\label{nt:fPN} for this value. Figure~\ref{fig:twolevel} shows a small example.

\begin{figure}[ht]
  \centering
  \includegraphics[page=3]{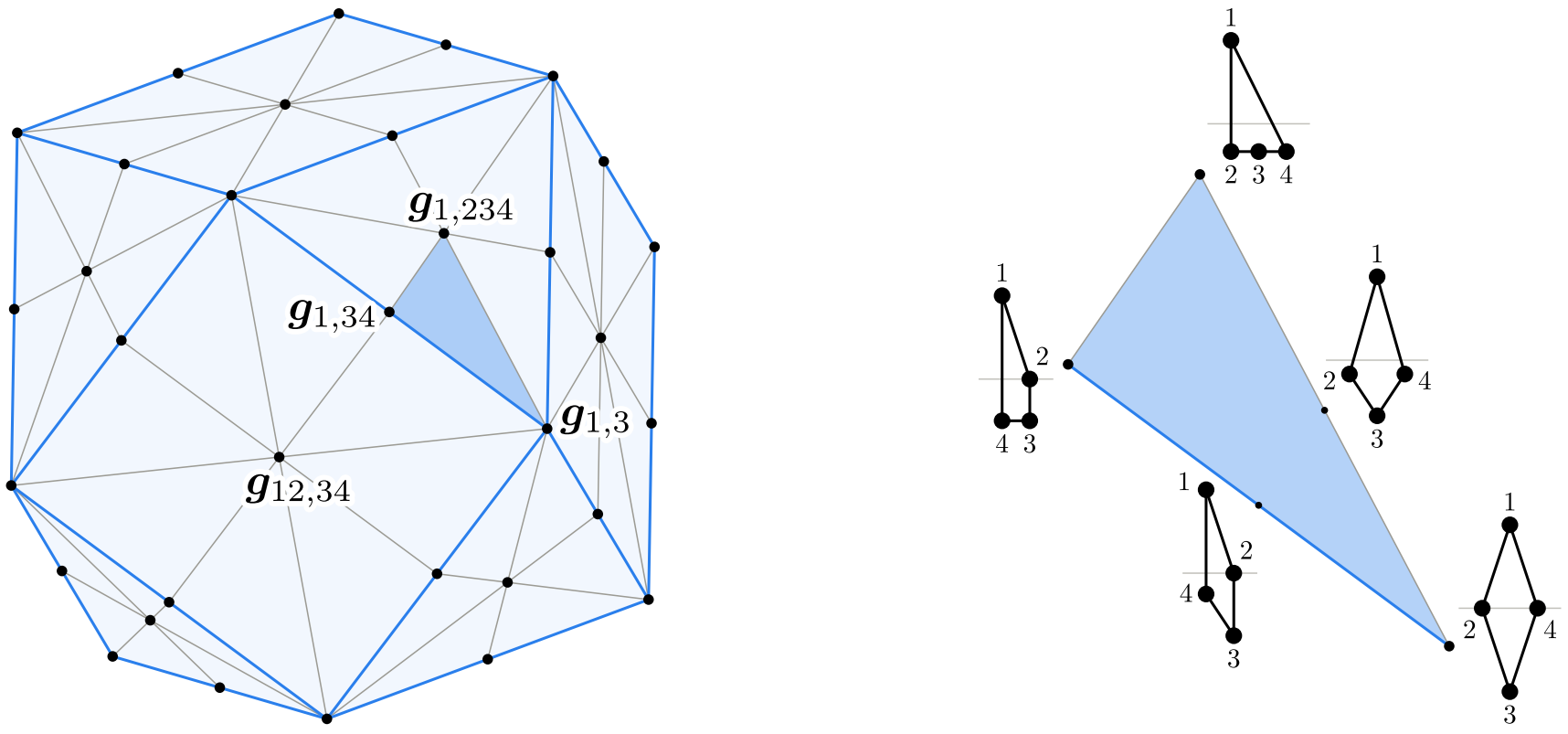}
  \caption{Left: the front of $\F$ for $n=4$ and its barycentric subdivision. Right: the shaded simplex, of the chain $(1,3)\prec(1,34)\prec(1,234)$, with some of its points as drawings of~$C_4$.}
  \label{fig:sd}
\end{figure}

The barycentric subdivision\label{nt:sd} $\sd\F$ of $\F$ is the geometric simplicial complex whose vertices are the barycenters of the faces of $\F$, and whose simplices are spanned by the barycenters of nested faces \cite[Sec.~1.7]{Mat03}. So its vertices are the two-level drawings, and its simplices correspond to the chains $(P_0,N_0)\prec\dots\prec(P_m,N_m)$ of $\Gamma$: $\sd\F$ is a geometric realization of the order complex\label{nt:Delta} $\Delta(\Gamma)$, the simplicial complex whose simplices are these chains. We write $|\Delta(\Gamma)|=\sd\F$ for this realization, and more generally, for a subposet $\Gamma'\subset\Gamma$, we write $|\Delta(\Gamma')|\subset\F$ for the union of the simplices of $\sd\F$ given by chains of $\Gamma'$. Figure~\ref{fig:sd} shows $\sd\F$ for $n=4$, and some drawings along one of its simplices.

\begin{lemma}\label{lem:linear}
The cost $f$ is linear on every simplex of $\sd\F$.
\end{lemma}

\begin{proof}
It suffices to show that, for every edge $uv\in E$, the difference $x_u-x_v$ has a constant sign on each simplex of $\sd\F$: then $|x_u-x_v|=\pm(x_u-x_v)$ there, with a fixed sign, and summing over the edges, $f$ is linear on the simplex. Since the simplex is the convex hull of its vertices, it is enough to check the sign at the vertices $\bm g_{P_0,N_0},\dots,\bm g_{P_m,N_m}$, where $(P_0,N_0)\prec\dots\prec(P_m,N_m)$. Suppose that $x_u>x_v$ at $\bm g_{P_i,N_i}$ and $x_u<x_v$ at $\bm g_{P_j,N_j}$, with say $i<j$ (the other case is symmetric). Then $u\in P_i$ or $v\in N_i$, hence $u\in P_j$ or $v\in N_j$, and so $x_u\ge x_v$ at $\bm g_{P_j,N_j}$, a contradiction.
\end{proof}

In particular, as in \cite{FHHHS26}, $f$ attains its minimum and its maximum over $\F$ on $\Gc$, and $b(G)$ and $B(G)$ are the least and the largest of the finitely many values $f(P,N)$.

\subsection{The \texorpdfstring{$\mathbf{Z}_2$}{Z2}-index}\label{ssec:index}

We use the language of \cite[Ch.~5]{Mat03}. A \emph{$\mathbf{Z}_2$-space} is a topological space $X$ with a continuous involution $\nu$, that is, a map with $\nu(\nu(\x))=\x$ for all $\x\in X$. A \emph{$\mathbf{Z}_2$-map} between $\mathbf{Z}_2$-spaces is a continuous map that commutes with the involutions. All the $\mathbf{Z}_2$-spaces in this paper are subsets $X\subset\R^V\setminus\{\bm 0\}$, or of some $\R^{d+1}\setminus\{\bm 0\}$, with $X=-X$ and the involution $\x\mapsto-\x$; we call such sets \emph{symmetric}, and a $\mathbf{Z}_2$-map between them is just a continuous odd map, $\varphi(-\x)=-\varphi(\x)$. The archetypal $\mathbf{Z}_2$-spaces are the spheres\label{nt:sphere} $S^d\subset\R^{d+1}$ (with $S^{-1}=\varnothing$); these are the ones to which we will, more often than not, compare the others.

The \emph{$\mathbf{Z}_2$-index}\label{nt:ind} of a symmetric set $X$ is
\[
  \ind(X)\coloneqq\min\{d\ge-1:\text{there is a $\mathbf{Z}_2$-map }X\to S^d\},
\]
with $\ind(X)=\infty$ if there is none. Thus $\ind(X)=-1$ only for $X=\varnothing$. Everything we need about the index rests on two basic facts,  collected in the next proposition: the index is monotone under $\mathbf{Z}_2$-maps, and the index of the $d$-dimensional sphere is $d$.

\begin{proposition}[{\cite[Prop.~5.3.2]{Mat03}}]\label{prop:index}
\leavevmode
\begin{enumerate}[label=(\roman*),itemsep=0pt]
  \item If there is a $\mathbf{Z}_2$-map $X\to Y$, then $\ind(X)\le\ind(Y)$; in particular, $\ind(A)\le\ind(X)$ for symmetric subsets $A\subset X$.
  \item $\ind(S^d)=d$.
\end{enumerate}
\end{proposition}

The inequality $\ind(S^d)\le d$ in (ii) is witnessed by the identity; the other one is the Borsuk--Ulam theorem, the only deep fact from topology we use. Two consequences will be used repeatedly. First, the map $\x\mapsto\x/\|\x\|_2$ is a $\mathbf{Z}_2$-homeomorphism from $\F$ onto the unit sphere of $\Hc$, so
\[
  \ind(\F)=n-2,
\]
and in the same way $\ind(\crossp^{n-1})=n-1$. More generally, for a linear subspace $L\subset\Hc$ of dimension $d+1$, the same map sends $\F\cap L$ onto the unit sphere of $L$, so $\ind(\F\cap L)=d$. Second, a $\mathbf{Z}_2$-map $X\to S^0=\{\pm1\}$ is the same as a splitting of $X$ into two disjoint sets $A$ and $-A$, both closed in $X$. So $\ind(X)\le0$ if and only if $X$ falls apart into two halves exchanged by $\x\mapsto-\x$, and $\ind(X)\ge1$ if and only if it does not.

For example, a pair $\{\y,-\y\}$ has index $0$, and so does any set made of two antipodal pieces. A symmetric closed curve containing $\y$ and $-\y$, on the other hand, does not split into two such halves, so its index is at least $1$. These are the two kinds of sets behind $b_2$ and $b_3$ in the next section: a drawing together with its upside-down copy, and a way of turning a drawing upside down and then downside up again symmetrically.

\section{The centered \texorpdfstring{$\ell_1$}{l1} spectrum}\label{sec:spectrum}

In this section we formally define the centered $\ell_1$ spectrum $0\le b_2\le\dots\le b_n$ of a finite fixed graph $G=(V,E)$ with $|V|=n$. We then check that the two ends of the sequence are indeed $b(G)$ and $B(G)$, and study the value $b_3$ of the example presented in the opening puzzle.

\subsection{Definition}\label{ssec:definition}

We now state precisely the definition sketched in the introduction.

\begin{definition}\label{def:spectrum}
For $k=2,\dots,n$, the \emph{$k$-th value of the centered $\ell_1$ spectrum} of $G$, or of its $\ell_1$ spectrum for short, is
\[
  b_k(G)\coloneqq\min_{\X}\ \max_{\x\in\X}f(\x),
\]
where $\X$ ranges over closed $\X\subset\F$ that are symmetric, $\X=-\X$, and with $\ind(\X)\ge k-2$. We say that such a set $\X$ is \emph{admissible} for $b_k$.
\end{definition}

As we have already done above, when $G$ is fixed we simply write $b_k$. We call $\max_{\x\in\X}f(\x)$, which exists since $\X$ is compact, the \emph{price} of $\X$; thus $b_k$ is the least possible price of an admissible family of drawings. We index from $2$ to match the Laplacian, whose $\lambda_1=0$ belongs to the constant vector: there is no $b_1$, since the constant drawings are not centered. As a first sanity check of the definition, we verify that the values $b_k$ do form a monotone sequence, and that the two ends indeed coincide with $b(G)$ and $B(G)$.

\begin{proposition}\label{prop:ends} The values of the $\ell_1$ spectrum satisfy
\begin{enumerate}[label=(\roman*),itemsep=0pt]
  \item $0\le b_2\le b_3\le\dots\le b_n$;
  \item $b_2=b(G) = \displaystyle\min_{\x\in\F}f(\x)$;
  \item $b_n=B(G) = \displaystyle\max_{\x\in\F}f(\x)$.
\end{enumerate}
\end{proposition}

\begin{proof}
(i) Since $f\ge0$, every price is nonnegative. A set $\X\subset\F$ admissible for $b_{k+1}$ is also admissible for $b_k$, so the minimum defining $b_k$ is taken over a larger family, and $b_k\le b_{k+1}$.

(ii) For any $\y\in\F$, the pair $\{\y,-\y\}$ is admissible for $b_2$ with price $f(\y)$, so 
\[
  b_2 = \min_{\X}\ \max_{\x\in\X}f(\x)
      \le\min_{\{\y,-\y\}}\ \max_{\x\in\{\y,-\y\}}f(\x) 
      = \min_{\y\in\F}\ f(\y)=b(G).
\]
On the other hand, note that $\ind(\X)\ge0$ implies $\X\ne\varnothing$, and for some $\y\in\X$ we have
\[
  \max_{\x\in\X}f(\x)\ \ge\ f(\y)\ \ge\ \min_{\x\in\F}f(\x)=b(G).
\]
Taking the minimum over admissible $\X$'s gives $b_2\ge b(G)$.

(iii) The feasible set $\F$ itself is admissible for $b_n$ as $\ind(\F)=n-2$. It has price $\max_{\x\in\F}f(\x)=B(G)$. Hence taking the minimum we have $b_n\le B(G)$. 

On the other hand, let $\X\varsubsetneq\F$ be closed and symmetric, and pick $\y\in\F\setminus\X$; by symmetry also $-\y\notin\X$. Let $W=\{\x\in\Hc:\langle\x,\y\rangle=0\}$ be the hyperplane of centered drawings orthogonal to $\y$, and let $\pi\colon\Hc\to W$ be the orthogonal projection onto it, $\pi(\x)=\x-(\langle\x,\y\rangle/\langle\y,\y\rangle)\y$. Now, let $S^{n-3}=\{\x\in W\colon\|\x\|_2=1\}$ be the unit sphere (of dimension $n-3$) of $W$. Note that $\pi(\x)\ne\bm 0$ for every $\x\in\X$, since otherwise $\x$ would be a multiple of $\y$, but the only multiples of $\y$ that lie in $\F$ are $\pm\y\notin\X$. Then $\varphi\colon\X\to S^{n-3}$ given by $\varphi(\x)=\pi(\x)/\|\pi(\x)\|_2$ is a $\mathbf{Z}_2$-map, and by Proposition~\ref{prop:index} we have $\ind(\X)\ \le\ \ind(S^{n-3})\ =\ n-3\ <\ n-2$, so $\X$ is not admissible for $b_n$. 

In other words, $\F$ is the only set admissible for $b_n$, and $b_n=B(G)$.
\end{proof}

The second half of part (iii) is the first topological argument in this paper. Lemma~\ref{lem:lower} turns the same idea into a general tool for lower bounds.

\subsection{A first example: the spectrum of \texorpdfstring{$C_4$}{C4}}\label{ssec:c4}

We now compute the whole spectrum of the cycle $C_4$ of the opening, using only Definition~\ref{def:spectrum} and Propositions~\ref{prop:index} and~\ref{prop:ends}.

The two ends are $b_2(C_4)=b(C_4)$ and $b_4(C_4)=B(C_4)$. Each edge satisfies $|x_u-x_v|\le|x_u|+|x_v|$, and each vertex lies on two edges, so $f(\x)\le2\|\x\|_1=2$ for every $\x\in\F$, and $f(\Bowtie)=2$ for $\Bowtie=(\tfrac14,-\tfrac14,\tfrac14,-\tfrac14)$. Hence $b_4(C_4)=2$. For the other end, going once around the cycle a drawing climbs from its lowest height to its highest and comes back, so $f(\x)\ge2(\max_v x_v-\min_v x_v)$. If $p$ vertices are at positive height and $q$ at negative height, then $\max_v x_v\ge\frac1{2p}$ and $\min_v x_v\le-\frac1{2q}$ with $p+q\le4$. Since $\frac1p+\frac1q\ge\frac4{p+q}\ge1$, we get $\max_v x_v-\min_v x_v\ge\frac12$ and $f(\x)\ge1$, while $f(\square)=1$ for $\square=(\tfrac14,\tfrac14,-\tfrac14,-\tfrac14)$. Hence $b_2(C_4)=1$.

\begin{figure}[ht]
  \centering
  \includegraphics[page=4]{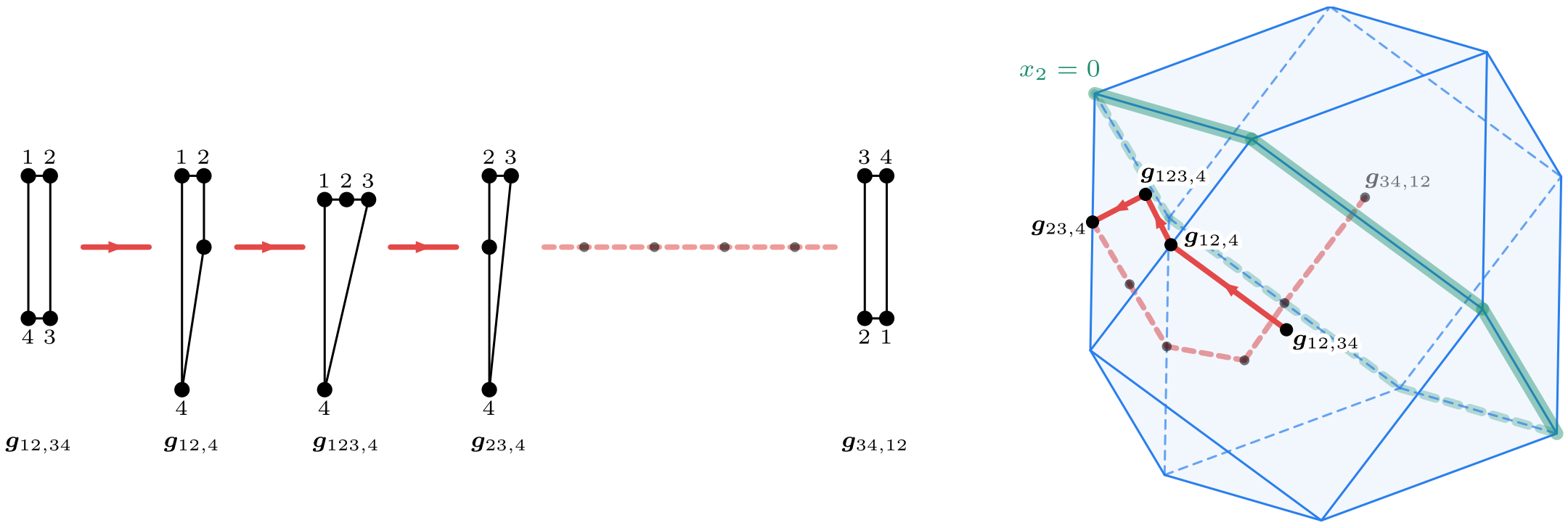}
  \caption{The flip of the opening as a path on the cuboctahedron shell $\F$ for $n=4$.}
  \label{fig:C4_cubo}
\end{figure}

For $b_3$, we first give an admissible set. The flip of the opening (Figure~\ref{fig:C4_cubo}) is the path from $\bm g_{12,34}=(\tfrac14,\tfrac14,-\tfrac14,-\tfrac14)$ to its upside-down copy. Between consecutive drawings of $\Gc$ in this path the cost changes linearly, as depicted in Figure~\ref{fig:C4_flip}; it stays at most $\tfrac32$ all along. Following this path by its upside-down copy closes a symmetric loop in $\F$, the image $\X$ of a $\mathbf{Z}_2$-map $S^1\to\F$. By Proposition~\ref{prop:index}, $\ind(\X)\ge\ind(S^1)=1$, so $\X$ is admissible for $b_3$ with price $\tfrac32$, and $b_3(C_4)\le\tfrac32$.

On the other hand, let $\X$ be admissible for $b_3$. If no drawing of $\X$ had $x_2=0$, then $\X$ would split into its drawings with $x_2>0$ and those with $x_2<0$. As discussed in Section~\ref{ssec:index}, this would mean $\ind(\X)\le0$. So $\X$ contains a drawing with $x_2=0$, and it is routine to check that every such drawing costs at least $\tfrac32$. Hence $b_3(C_4)=\tfrac32$, and the spectrum of $C_4$ is
\[
  (b_2,b_3,b_4)=(1,\tfrac32,2).
\]

The odd function $\x\mapsto x_2$ (any of the four coordinates would do) plays here the role of the projection $\pi$ in the proof of Proposition~\ref{prop:ends}(iii); both are instances of the test maps of Lemma~\ref{lem:lower}.

In this case $n=4$, $\F$ is the boundary of the usual cuboctahedron, which is topologically a sphere. We can think of it as the sea-level surface of a small planet, and of $f$ as the altitude of its landscape. The lowest points, where $b_2$ is attained, form pits, valleys and canyons; the highest peaks of its mountains are where $b_n$ is attained. For $C_4$ they lie at heights $1$ and $2$. We will meet this metaphor again in Section~\ref{ssec:flips}.

\section{On the computation of the spectrum}\label{sec:computation}

Computing $b_k$ has two halves, as the example of $C_4$ shows. An upper bound $b_k\le t$ needs a single admissible set of price at most $t$, and we obtain it from a sphere of cheap drawings. A lower bound $b_k\ge t$ is a statement about every admissible set, and we obtain it from a test map whose zeros are all expensive. Later in this section, we replace the infinitely many candidate sets by finitely many, built from two-level drawings. This allows a combinatorial approach to the computation, and also shows that the minimum defining $b_k$ is in fact always attained.

\begin{description}%
\item[Upper bounds.] A sphere of cheap drawings is enough to bound $b_k$ from above. That is, an odd mapping from a sphere whose images are all cheap drawings.

\begin{lemma}\label{lem:upper}
Let $t\ge0$. If there is a $\mathbf{Z}_2$-map $\varphi\colon S^{k-2}\to\F$ with $f(\varphi(\bm u))\le t$ for every $\bm u\in S^{k-2}$, then $b_k\le t$.
\end{lemma}

\begin{proof}
The image $\X=\varphi(S^{k-2})$ is compact, hence closed, and it is symmetric since $\varphi(-\bm u)=-\varphi(\bm u)$. As $\varphi$ is a $\mathbf{Z}_2$-map $S^{k-2}\to\X$, Proposition~\ref{prop:index} gives $\ind(\X)\ge\ind(S^{k-2})=k-2$. So $\X$ is admissible for $b_k$, with price at most $t$.
\end{proof}

\item[Lower bounds.] A lower bound has to hold for every admissible set at once, so it needs an obstruction that all of them must meet. That is, an odd mapping whose zeros are all expensive drawings, a \emph{test map} in the language of \cite{Mat03}.

\begin{lemma}\label{lem:lower}
Let $t\ge0$. If there is a continuous map $\varphi\colon\F\to\R^{k-2}$ with $\varphi(-\x)=-\varphi(\x)$ for every $\x\in\F$, and with $f(\x)\ge t$ for every $\x\in\F$ such that $\varphi(\x)=\bm0$, then $b_k\ge t$.
\end{lemma}

\begin{proof}
Let $\X\subset\F$ be closed and symmetric with price less than $t$. Then $\varphi$ does not vanish on $\X$, so $\x\mapsto\varphi(\x)/\|\varphi(\x)\|_2$ is a $\mathbf{Z}_2$-map $\X\to S^{k-3}$, and Proposition~\ref{prop:index} gives $\ind(\X)\le k-3$. So $\X$ is not admissible for $b_k$. In other words, every admissible set has price at least $t$.
\end{proof}
\end{description}

Both lemmas are statements about where the cheap drawings are located inside $\F$. This leads us to the \emph{sublevel set}\label{nt:sublevel} of $f$ at price $t\ge0$, that is
\[
  \F_{\le t}\coloneqq\{\x\in\F\colon f(\x)\le t\}, 
\]
the set of all drawings of cost at most $t$. It is closed, and it is symmetric since $f(-\x)=f(\x)$. A set $\X\subset\F$ has price at most $t$ exactly when $\X\subset\F_{\le t}$, so the sublevel set is the largest candidate of its price.

\begin{proposition}\label{prop:sublevel}
Let $t\ge0$. There is a set admissible for $b_k$ with price at most $t$ if and only if $\ind(\F_{\le t})\ge k-2$.
\end{proposition}

\begin{proof}
If $\ind(\F_{\le t})\ge k-2$, then $\F_{\le t}$ itself is admissible for $b_k$, with price at most $t$. Conversely, if $\X$ is admissible for $b_k$ with price at most $t$, then $\X\subset\F_{\le t}$, and Proposition~\ref{prop:index} gives $\ind(\F_{\le t})\ge\ind(\X)\ge k-2$.
\end{proof}

In other words, we can characterize $b_k$ in terms of sublevel sets: 
\[
  b_k=\min\{t\ge0:\ \ind(\F_{\le t})\ge k-2\}.
\]
This is how we compute in practice: raise the price $t$ starting from $0$, watch the set $\F_{\le t}$ of affordable drawings grow, and record the prices at which its index goes up. The first difficulty is that $\F_{\le t}$ is an infinite set, changing with every $t$. In the next subsection we replace it by a finite one.

\subsection{The finite model}\label{ssec:finite}

The sublevel set $\F_{\le t}$ can be replaced by a finite object, built from the two-level drawings of $\Gc$ that cost at most $t$. The reason is the one we saw in Section~\ref{ssec:shells}: the cost is linear on each simplex of the barycentric subdivision $\sd\F$. For $t\ge0$ let\label{nt:Gammat}
\[
  \Gamma_{\le t}\coloneqq\{(P,N)\in\Gamma\colon f(P,N)\le t\},
\]
the pairs whose two-level drawings cost at most $t$, as a subposet of $\Gamma$. Its order complex $\Delta(\Gamma_{\le t})$ is a subcomplex of $\Delta(\Gamma)$, and we write $|\Delta(\Gamma_{\le t})|\subset\F$ for the union of the corresponding simplices of $\sd\F$, namely those whose vertices all cost at most $t$. This set is closed, and symmetric since $f(N,P)=f(P,N)$.

The finite model rests on a standard fact: for a function that is linear on each simplex of a complex, the sublevel set deformation-retracts onto the full subcomplex spanned by the vertices below the level. Zhang uses this to give a finite description of Chang's min--max values, of which Theorem~\ref{thm:finite} is the centered counterpart \cite[Claims~2.1 and~3.7, and Remark~3.1]{Zha25}; the approach goes back to \cite{JZ24}. We need the retraction to be odd. The usual one is, and we include its short proof.

The retraction is explicit. Every $\x\in\F$ is in a unique way a convex combination $\x=\sum_{\bm g\in\Gc}\alpha_{\bm g}(\x)\,\bm g$ in which the drawings $\bm g$ with $\alpha_{\bm g}(\x)>0$ form a simplex of $\sd\F$; the barycentric coordinates $\alpha_{\bm g}$ are continuous on $\F$. Given $t$, call $\bm g\in\Gc$ \emph{cheap} if $f(\bm g)\le t$, and let $U_t$ be the set of drawings $\x\in\F$ with $\alpha_{\bm g}(\x)>0$ for some cheap $\bm g$ (it contains $\F_{\le t}$, as we check below, but usually also more expensive drawings). On $U_t$, forget the vertices that are not cheap and rescale:
\begin{equation}\label{eq:rho}
  \rho(\x)\coloneqq\frac{\sum_{\bm g\text{ cheap}}\alpha_{\bm g}(\x)\,\bm g}{\sum_{\bm g\text{ cheap}}\alpha_{\bm g}(\x)}.
\end{equation}
So $\rho$ is continuous on $U_t$, and it is odd: $-\bm g$ is cheap exactly when $\bm g$ is, and $\alpha_{-\bm g}(-\x)=\alpha_{\bm g}(\x)$, so the sums in \eqref{eq:rho} for $-\x$ are those for $\x$ with each $\bm g$ replaced by $-\bm g$. The cheap drawings $\bm g$ with $\alpha_{\bm g}(\x)>0$ are vertices of one simplex of $\sd\F$, so their pairs form a chain in $\Gamma_{\le t}$, and the simplex they span lies in $|\Delta(\Gamma_{\le t})|$. Since $\rho(\x)$ is a convex combination of them, it lies in that simplex. Thus $\rho$ maps $U_t$ into $|\Delta(\Gamma_{\le t})|$, and it is the identity there.

\begin{lemma}\label{lem:retract}
For every $t\ge0$, the straight-line homotopy from the identity to $\rho$ is an odd deformation retraction of $\F_{\le t}$ onto $|\Delta(\Gamma_{\le t})|$.
\end{lemma}

\begin{proof}
We check that $\F_{\le t}\subset U_t$, that $|\Delta(\Gamma_{\le t})|\subset\F_{\le t}$, and that the homotopy stays in $\F_{\le t}$. By Lemma~\ref{lem:linear}, $f(\x)=\sum_{\bm g}\alpha_{\bm g}(\x)f(\bm g)$. If every $\bm g$ with positive weight had cost more than $t$, then $f(\x)>t$, so $\F_{\le t}\subset U_t$; and a simplex whose vertices all cost at most $t$ lies in $\F_{\le t}$. Since $\x$ and $\rho(\x)$ lie in a common simplex of $\sd\F$, the segment between them stays in it, and by Lemma~\ref{lem:linear} the cost along it is at most $\max\{f(\x),f(\rho(\x))\}\le t$. So $H_s(\x)=(1-s)\x+s\rho(\x)$, for $0\le s\le1$, is a homotopy in $\F_{\le t}$ from the identity to $\rho$. It is odd because $\rho$ is, and it fixes $|\Delta(\Gamma_{\le t})|$ because $\rho$ does.
\end{proof}

\begin{theorem}\label{thm:finite}
For every $t\ge0$,
\[
  \ind(\F_{\le t})=\ind|\Delta(\Gamma_{\le t})|.
\]
Consequently, the minimum in Definition~\ref{def:spectrum} is attained, and
\[
  b_k=\min\bigl\{t\in f(\Gamma)\colon\ \ind|\Delta(\Gamma_{\le t})|\ge k-2\bigr\}.
\]
\end{theorem}

\begin{proof}
The inclusion $|\Delta(\Gamma_{\le t})|\subset\F_{\le t}$ and the deformation retraction of Lemma~\ref{lem:retract} give $\mathbf{Z}_2$-maps in both directions, so Proposition~\ref{prop:index} gives the equality.

For the second part, let $i(t)=\ind(\F_{\le t})$. It is nondecreasing in $t$, since the sets $\F_{\le t}$ grow with $t$. By the first part it depends only on the poset $\Gamma_{\le t}$, which changes only when $t$ reaches one of the finitely many values of $f(\Gamma)$. And $i(t)=\ind(\F)=n-2$ once $t\ge B(G)$. So the prices $t$ with $i(t)\ge k-2$ form an interval $[t^*,\infty)$ with $t^*\in f(\Gamma)$. By Proposition~\ref{prop:sublevel}, there is a set admissible for $b_k$ of price at most $t$ exactly when $t\ge t^*$. Hence the least price of an admissible set exists and equals $t^*$.
\end{proof}

Theorem~\ref{thm:finite} reduces the computation of the spectrum to a finite combinatorial object. The only prices that matter are the values $f(P,N)$ of the two-level drawings, and at each of them we only need to know the index of a finite simplicial complex. Note that this complex is usually strictly contained in the sublevel set: a simplex of $\sd\F$ with both cheap and expensive vertices may contribute to $\F_{\le t}$ more than its cheap face, and to $|\Delta(\Gamma_{\le t})|$ only that face. What the theorem says is that nothing is lost for the index. Both sets can be seen graphically, side by side, in the two small examples, which we work out next.

\subsection{Two small examples: the paths \texorpdfstring{$P_3$ and $P_4$}{P3 and P4}}\label{ssec:paths}

We now follow the sublevel set $\F_{\le t}$ and its complex $|\Delta(\Gamma_{\le t})|$ as the price $t$ rises, first for a path on three vertices and then for a path on four.

\begin{figure}[ht]
  \centering
  \includegraphics[page=5]{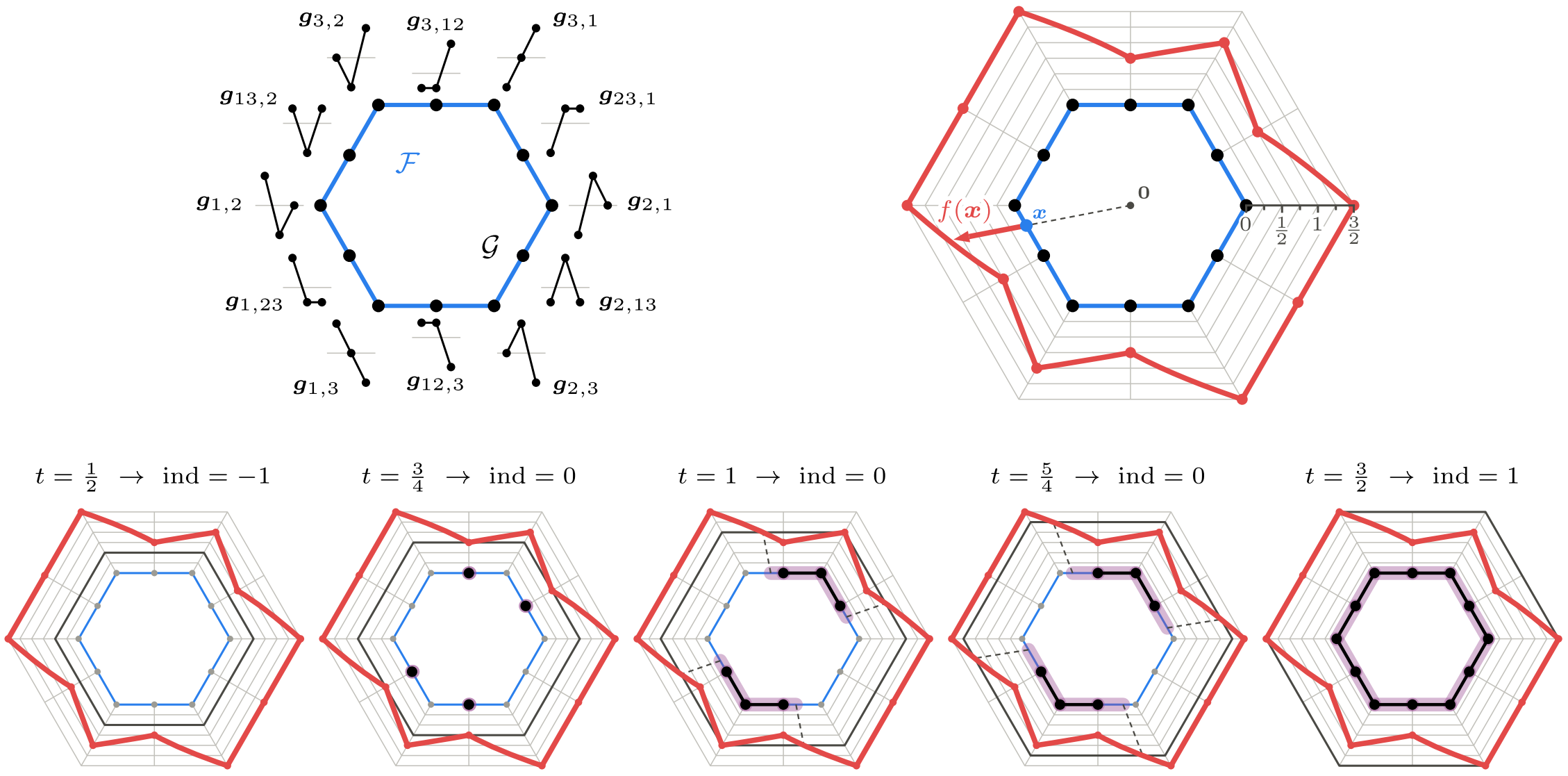}
  \caption{The sublevel sets $\F_{\le t}$ \keyFone{} of $P_3$ and their complexes $|\Delta(\Gamma_{\le t})|$ \keyGammaone.}
  \label{fig:P3}
\end{figure}

Consider the path $P_3$ with vertex set $V=\{1,2,3\}$ and edges $12$ and $23$. Here $n=3$, so $\F$ is a hexagon, and $\Gc$ consists of its six vertices and the six midpoints of its edges, shown in the top left of Figure~\ref{fig:P3}. To see the cost on all of $\F$ at once, we plot it radially: from each drawing $\x\in\F$ we go outward, along the ray from $\bm0$ through $\x$, a distance proportional to $f(\x)$, as in the top right. On $\Gc$ the cost takes three values: $\tfrac34$ at $\bm g_{1,23}$, $\bm g_{12,3}$ and their upside-down drawings, $1$ at $\bm g_{1,3}$ and $\bm g_{3,1}$, and $\tfrac32$ at the other six. The bottom row shows the sublevel set $\F_{\le t}$ and its complex $|\Delta(\Gamma_{\le t})|$ as the price $t$ rises.

Below $t=\tfrac34$ both sets are empty. At $t=\tfrac34$ both consist of the four cheapest two-level drawings, two pairs of antipodal points, so the index is $0$ and $b_2(P_3)=\tfrac34$. At $t=1$ the complex consists of two antipodal paths of two edges each, $\bm g_{1,23}$, $\bm g_{1,3}$, $\bm g_{12,3}$ and their upside-down drawings. The sublevel set contains, in addition, the first third of each of the four edges leaving these paths: these are the pieces that the map $\rho$ of~\eqref{eq:rho} pushes back onto the ends of the paths. Neither set contains a drawing together with its upside-down copy in one piece, so the index is still $0$. For $1<t<\tfrac32$ the four pieces keep growing while the complex stays the same, as at $t=\tfrac54$. At $t=\tfrac32$ both sets are the whole hexagon, of index $1$, so $b_3(P_3)=\tfrac32$. The spectrum of $P_3$ is $(\tfrac34,\tfrac32)$.

Next we consider the path $P_4$ with vertex set $V=\{1,2,3,4\}$ and edges $12$, $23$ and $34$. Now $\F$ is the cuboctahedron, and Figure~\ref{fig:P4} shows it from the same side as Figure~\ref{fig:C4_cubo}. We draw only its front: all the sets involved are symmetric, so the back is the antipodal image of the front. The complexes now contain triangles, which are hatched. The figure shows both sets at every value of $f$ on $\Gc$, and at a few prices in between.

\begin{figure}[ht]
  \centering
  \includegraphics[page=6]{figs/figures.pdf}
  \caption{The sublevel sets $\F_{\le t}$ \keyF{} of $P_4$ and their complexes $|\Delta(\Gamma_{\le t})|$ \keyGamma, on the front of the cuboctahedron.}
  \label{fig:P4}
\end{figure}

The cheapest two-level drawing is $\bm g_{12,34}$, at the center of the picture, with cost $\tfrac12$, so $b_2(P_4)=\tfrac12$. As $t$ rises, the complex grows in separate pieces, each disjoint from its antipodal image, and the index stays $0$. At $t=1$ the pieces around $\bm g_{12,34}$ join into one piece that connects two antipodal points, so it contains a drawing together with its upside-down copy: the index is $1$, and $b_3(P_4)=1$. This is also the price at which the first triangles appear. From there on both sets keep growing until they cover at $t=2=b_4(P_4)$. The spectrum of $P_4$ is $(\tfrac12,1,2)$.

In both examples the complex changes only at the values of $f$ on $\Gc$, while the sublevel set changes with every $t$, and the index goes up exactly at the values $b_k$.

\subsection{Flips and the third value}\label{ssec:flips}

In the planet picture of Section~\ref{ssec:c4}, $b_2$ and $b_n$ are the altitudes of the lowest pits and of the highest peaks. The third value also has a direct description: it is the lowest altitude at which one can travel from a point of the planet to its antipode, the height of the highest mountain pass on the best route. This is the mountain pass picture of critical point theory, see for example \cite{Bis15}; Chang \cite{Cha16} uses it for the min--max values of the $1$-Laplacian. 

A \emph{flip} is a path $\gamma\colon[0,1]\to\F$ that ends at the upside-down copy of where it starts, $\gamma(1)=-\gamma(0)$, and its \emph{price} is the price of its image, $\max_{s\in[0,1]}f(\gamma(s))$. The movement of the opening is a flip of $C_4$ of price $\tfrac32$.

\begin{proposition}\label{prop:flips}
$b_3(G)$ is the least price of a flip.
\end{proposition}

\begin{proof}
Let $\gamma$ be a flip. Following $\gamma$ and then its upside-down copy $-\gamma$ gives a $\mathbf{Z}_2$-map $S^1\to\F$ through drawings of cost at most the price of $\gamma$, so Lemma~\ref{lem:upper} gives that $b_3$ is at most that price. Hence $b_3$ is at most the price of every flip.

Conversely, let $t=b_3$. By Theorem~\ref{thm:finite}, the complex $|\Delta(\Gamma_{\le t})|$ has index at least $1$. Its connected components are exchanged in pairs by $\x\mapsto-\x$, unless some component is mapped to itself. If none were, sending one component of each pair to $1$ and the other to $-1$ would be a $\mathbf{Z}_2$-map to $S^0$, and the index would be $0$ by Proposition~\ref{prop:index}. So some component contains a two-level drawing $\bm g$ together with $-\bm g$, and a path along its edges from $\bm g$ to $-\bm g$ is a flip. It lies in $|\Delta(\Gamma_{\le t})|\subset\F_{\le t}$, so its price is at most $b_3$.
\end{proof}

The flip found in the proof runs along edges of $\sd\F$, from one two-level drawing to the next, so the least price is attained by such a flip. It also gives a brute-force algorithm for $b_3$: adding the pairs of $\Gamma$ in order of cost, $b_3$ is the first cost at which some $(P,N)$ and $(N,P)$ fall in the same component of the comparability graph. Since $\Gamma$ is exponentially large, this takes exponential time.

\begin{figure}[ht]
  \centering
  \includegraphics[page=7]{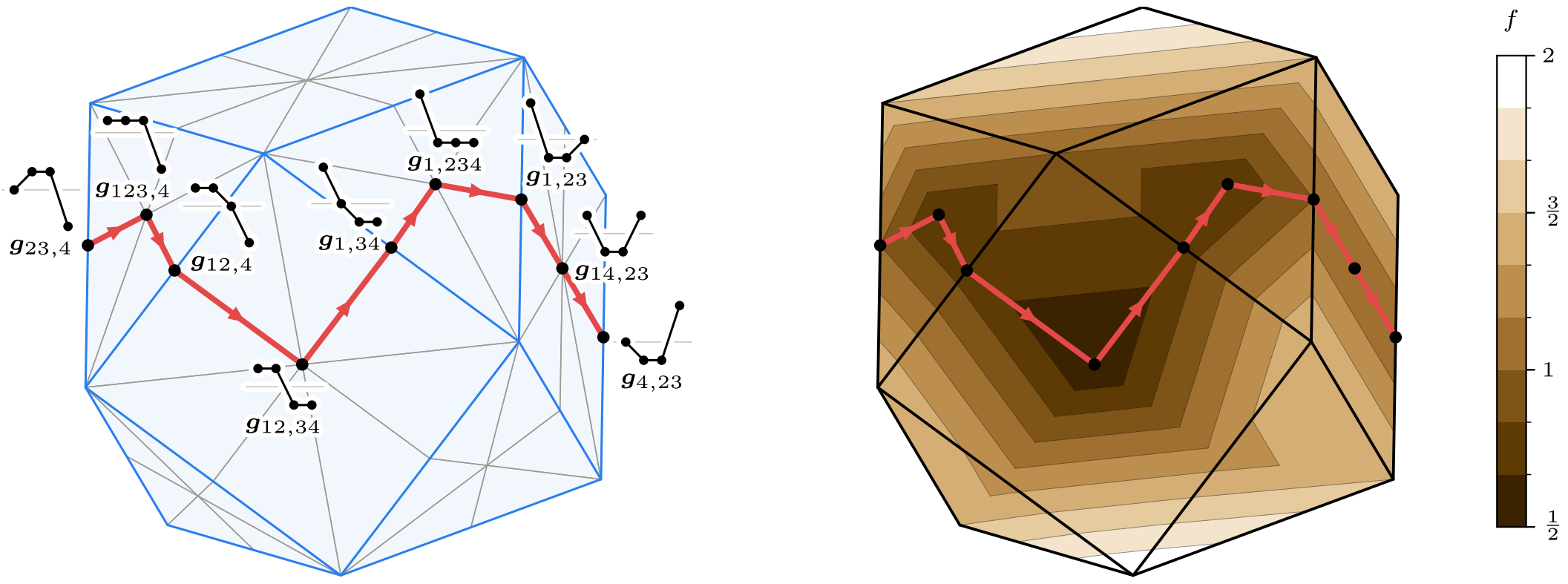}
  \caption{A flip of $P_4$ of price $b_3(P_4)=1$, on $\F$ and over the landscape of $f$.}
  \label{fig:P4_flip}
\end{figure}

Figure~\ref{fig:P4_flip} shows a flip of $P_4$ of price $b_3(P_4)=1$, through the two-level drawings
\[
  \begin{array}{c|ccccccccc}
    \bm g & \bm g_{23,4} & \bm g_{123,4} & \bm g_{12,4} & \bm g_{12,34} & \bm g_{1,34} & \bm g_{1,234} & \bm g_{1,23} & \bm g_{14,23} & \bm g_{4,23}\\ \hline
    \rule{0pt}{2.5ex}f(\bm g) & 1 & \tfrac23 & \tfrac34 & \tfrac12 & \tfrac34 & \tfrac23 & 1 & 1 & 1
  \end{array}
\]
On the left, each of them is shown next to its point of $\F$; on the right, the flip runs over the landscape of $f$. It goes down into the valley around $\bm g_{12,34}$ and comes back up to height $1$, the height at which it starts, and it never climbs higher.

In the planet picture, the pairs $\pm\bm g_{1,23}$, $\pm\bm g_{14,23}$ and $\pm\bm g_{4,23}$ are the mountain passes: every flip of $P_4$ of price $1$ goes through one drawing of each pair, and removing any one of them from $\Gamma_{\le1}$ brings the index back to $0$ (see the panel $t=1$ of Figure~\ref{fig:P4}). The pair $\pm\bm g_{1,4}$ also costs $1$, but it is not a pass: the flip of Figure~\ref{fig:P4_flip} avoids it.

\subsection{Hardness}\label{ssec:hardness}

The first value $b_2$ is NP-hard to compute~\cite{AD24}, and the last value $b_n$ is easy~\cite{FHHHS26}. Adding an isolated vertex shows that the difficulty does not stop at $b_2$. Let $G+w$ denote the graph $G$ with an added isolated vertex $w$, and let $n$ be the number of vertices of $G$. Since $w$ has no edges, the two-level drawing with $w$ alone at the top and all of $G$ at the bottom costs $0$, so $b_2(G+w)=0$; the next value is the first value of $G$.

\begin{lemma}\label{lem:isolated}
For every graph $G$, $b_3(G+w)=b_2(G)$.
\end{lemma}

\begin{proof}
We use the flips of Proposition~\ref{prop:flips}. Let $\gamma$ be a flip of $G+w$ from $\bm y$ to $-\bm y$. Either $y_w=0$, or the coordinate of $w$ changes sign along $\gamma$; in both cases $\gamma$ passes through a drawing $\x$ with $x_w=0$. Restricted to the vertices of $G$, this $\x$ is a centered drawing of $G$ of spread one, and its cost is the same, since $w$ has no edges. So the price of $\gamma$ is at least $b_2(G)$, and by Proposition~\ref{prop:flips} so is $b_3(G+w)$.

Conversely, let $\bm y$ be a drawing of $G$ of cost $b_2(G)$, extended by $y_w=0$, and let $\bm g=\bm g_{\{w\},V(G)}$, the two-level drawing with $w$ alone at the top, which costs $0$. For $0<s\le1$, let $\bm z=s\bm y+(1-s)\bm g$ be the convex combination of $\bm y$ and $\bm g$ with weights $s$ and $1-s$. It is centered, and since $g_w=\tfrac12$ and $g_v=-\tfrac1{2n}$ for the other vertices,
\[
  \|\bm z\|_1\ \ge\ \tfrac{1-s}2+\sum_{v\ne w}\bigl(s|y_v|-\tfrac{1-s}{2n}\bigr)\ =\ s.
\]
By convexity and positive homogeneity of $f$, the drawing $\bm z/\|\bm z\|_1\in\F$ costs $f(\bm z)/\|\bm z\|_1\le s\,f(\bm y)/s=b_2(G)$. So the segment from $\bm y$ to $\bm g$, rescaled into $\F$, is a path of price $b_2(G)$, and so is the segment from $\bm g$ to $-\bm y$. Together they form a flip of price $b_2(G)$.
\end{proof}

\begin{theorem}\label{thm:hard}
Computing $b_3(G)$ is NP-hard.
\end{theorem}

\begin{proof}
Computing $b_2(G)$ is NP-hard \cite[Corollary~3.5]{AD24}, since $b_2(G)$ is $\tfrac n2$ times the uniform sparsest cut of $G$, whose computation is NP-hard~\cite{BBPP12}. By Lemma~\ref{lem:isolated}, $b_2(G)=b_3(G+w)$, and $G+w$ is built from $G$ in polynomial time.
\end{proof}

Is Lemma~\ref{lem:isolated} the first step of a shift of the whole spectrum, $b_{k+1}(G+w)=b_k(G)$ for every $k$? If so, the argument of Theorem~\ref{thm:hard} shows that every fixed $b_k$ is NP-hard. We can take one more step, with a flip in place of a single drawing.

\begin{lemma}\label{lem:isolated4}
For every graph $G$ with $n\ge3$, $b_4(G+w)=b_3(G)$.
\end{lemma}

\begin{proof}
The argument is that of Lemma~\ref{lem:isolated}, one dimension higher. Let $\X$ be admissible for $b_4(G+w)$, and let $Z\subset\X$ be the set of its drawings with $x_w=0$. Suppose, for the sake of contradiction, that $\ind(Z)\le0$, that is, $Z=A\cup(-A)$ with $A$ closed and disjoint from $-A$ (see Section~\ref{ssec:index}). Then
\[
  h(\x)=\frac{d(\x,-A)-d(\x,A)}{d(\x,-A)+d(\x,A)},
\]
with $h=0$ if $Z=\varnothing$, is a continuous function on $\X$, odd since $d(-\x,A)=d(\x,-A)$, and equal to $\pm1$ on $\pm A$. The map $\x\mapsto(h(\x),x_w)$ is odd and has no zeros on $\X$: where $x_w=0$ we have $\x\in Z$, and there $h(\x)=\pm1$. Normalizing it gives a $\mathbf{Z}_2$-map $\X\to S^1$, so $\ind(\X)\le1$, a contradiction. So $\ind(Z)\ge1$. Restricted to the vertices of $G$, the drawings of $Z$ form a set admissible for $b_3(G)$ with the same costs, so the price of $\X$ is at least $b_3(G)$.

Conversely, let $\gamma$ be a flip of $G$ of price $b_3(G)$, extended by $x_w=0$. Following $\gamma$ and then $-\gamma$ gives a $\mathbf{Z}_2$-map $\bm u\mapsto\y(\bm u)$ from $S^1$ to drawings of cost at most $b_3(G)$. With $\bm g=\bm g_{\{w\},V(G)}$, consider
\[
  \bm z(\bm u,\theta)=\cos\theta\,\y(\bm u)+\sin\theta\,\bm g,\qquad \bm u\in S^1,\ \theta\in[-\tfrac\pi2,\tfrac\pi2].
\]
At $\theta=\pm\frac\pi2$ it is $\pm\bm g$ for every $\bm u$, so this is a map from $S^2$, and $\bm z(-\bm u,-\theta)=-\bm z(\bm u,\theta)$. The same estimate as in that proof gives $\|\bm z\|_1\ge\cos\theta$, and $\bm g$ is constant on the vertices of $G$, so $f(\bm z)=\cos\theta\,f(\y(\bm u))\le\cos\theta\,b_3(G)$. Hence $\bm z/\|\bm z\|_1$ is a $\mathbf{Z}_2$-map $S^2\to\F$ through drawings of cost at most $b_3(G)$, and Lemma~\ref{lem:upper} gives $b_4(G+w)\le b_3(G)$.
\end{proof}

\begin{theorem}\label{thm:hard4}
Computing $b_4(G)$ is NP-hard.
\end{theorem}

\begin{proof}
By Lemmas~\ref{lem:isolated} and~\ref{lem:isolated4}, $b_4(G+w+w')=b_3(G+w)=b_2(G)$, where $w'$ is a second isolated vertex, and we conclude as in the proof of Theorem~\ref{thm:hard}.
\end{proof}

The first half of the proof of Lemma~\ref{lem:isolated4} works for every $k$: cutting an admissible set by $x_w=0$ lowers its index by at most one, so $b_{k+1}(G+w)\ge b_k(G)$. The second half needs a set of price $b_k(G)$ that is the image of a sphere $S^{k-2}$. For $k=2$ and $k=3$ there is one, a pair of antipodal drawings and a flip followed by its upside-down copy, but for larger $k$ a set of index $k-2$ need not contain the image of $S^{k-2}$. So whether the shift extends beyond $k=3$ remains open.

The graphs produced by these reductions are disconnected. For $b_3$ this can be avoided by considering two copies of $G$ joined by a single edge: the two-level drawing that puts one copy at the top and the other at the bottom costs only $\frac1n$, and it plays the role of the isolated vertex.

\begin{lemma}\label{lem:bridge}
Let $G$ be a connected graph and $a\in V$. Let $H$ be the graph formed by $G$, a disjoint copy of $G$ on a vertex set $V'$, and one more edge, the \emph{bridge}, joining $a$ to its copy $a'$. Then $b_3(H)=b_2(G)$.
\end{lemma}

\begin{proof}
We write $S'\subset V'$ for the copy of a set $S\subset V$. Let $\beta=b_2(G)$.

For the lower bound, let $\X$ be admissible for $b_3(H)$, so that $\ind(\X)\ge1$, and let $s(\x)=\sum_{v\in V}x_v$. The odd function $s$ has a zero $\x\in\X$, since otherwise $\x\mapsto s(\x)/|s(\x)|$ would be a $\mathbf{Z}_2$-map $\X\to S^0$. At this zero, write $\x=\y+\y'$, where $\y$ agrees with $\x$ on $V$ and vanishes on $V'$, and $\y'$ the other way round. Seen as drawings of $G$, both are centered, so they cost at least $\beta\|\y\|_1$ and $\beta\|\y'\|_1$, by Proposition~\ref{prop:ends} and the homogeneity of $f$. Dropping the bridge, the cost of $\x$ in $H$ is $f(\x)\ge\beta\|\y\|_1+\beta\|\y'\|_1=\beta\|\x\|_1=\beta$.

For the upper bound, by Proposition~\ref{prop:flips} it suffices to find a flip of $H$ of price at most $\beta$. The graph automorphism $\sigma$ of $H$ that swaps each vertex with its copy acts on drawings by permuting coordinates. This maps $\F$ to itself and preserves the cost, and it turns the two-level drawing $\bm g_{V',V}$ upside down. So if $\gamma$ is a path from $\bm g_{V',V}$ to a drawing fixed by $\sigma$, then $\gamma$ followed by its image under $\sigma$, traversed backwards, is a flip of the same price as $\gamma$.

Let $(P,N)$ be an ordered quasi-bipartition of $G$ with $f(P,N)=\beta$, chosen, after swapping $P$ and $N$ if necessary, with $a\notin N$. Let $\gamma$ run along the segments between consecutive two-level drawings of $H$ in the list
\[
  (V',V),\quad (V',N),\quad (V'\cup P,N),\quad (P\cup P',N),\quad (P\cup P',N\cup N').
\]
In each step one part grows or shrinks and the other stays, so consecutive pairs are comparable in the poset $\Gamma$ of $H$. So each segment lies in a simplex of $\sd\F$, for $H$, and by Lemma~\ref{lem:linear} the cost along it is at most its cost at one of its ends. The last drawing is fixed by $\sigma$.

It remains to bound the five costs. Since $G$ is connected, $\xi(S)\ge1/|S|>1/n$ for every nonempty $S\varsubsetneq V$, so $\beta>1/n$. Let $d=|\delta(P)|\ge1$. Since $a\notin N$, the bridge is not cut by $N$ or by $N\cup N'$; since $a\in P$ exactly when $a'\in P'$, it is not cut by $P\cup P'$ either. Hence the five costs in $H$ are
\begin{align*}
  f(V',V)&=\tfrac1n,\\
  f(V',N)&=\tfrac12\bigl(\tfrac1n+\xi(N)\bigr),\\
  f(V'\cup P,N)&\le\tfrac12\Bigl(\tfrac{d+1}{n+|P|}+\xi(N)\Bigr),\\
  f(P\cup P',N)&=\beta,\\
  f(P\cup P',N\cup N')&=\beta.
\end{align*}
The first two are at most $\beta$ because $\frac1n<\xi(P)$. So is the third, because $\frac{d+1}{n+|P|}\le\frac d{|P|}=\xi(P)$ is equivalent to $|P|\le dn$.
\end{proof}

\begin{theorem}\label{thm:hard-connected}
Computing $b_3(G)$ is NP-hard, even for connected graphs.
\end{theorem}

\begin{proof}
Computing $b_2(G)$ is NP-hard already for connected graphs, since $b_2(G)=0$ exactly when $G$ is disconnected (Proposition~\ref{prop:zeros}), which can be checked in polynomial time. For connected $G$, the graph $H$ of Lemma~\ref{lem:bridge} is connected, has $2n$ vertices, and $b_3(H)=b_2(G)$.
\end{proof}

We do not know whether $b_4$ is still NP-hard on connected graphs. We also do not know whether deciding $b_3\le t$ is in NP: a flip of price at most $t$ is a certificate, but it may pass through exponentially many two-level drawings. In fact, by the proof of Proposition~\ref{prop:flips}, deciding $b_3\le t$ is a reconfiguration problem, from a pair $(P,N)$ to $(N,P)$ through comparable pairs of cost at most $t$; such problems are often PSPACE-hard~\cite{vdH13,Nis18}, and we do not know whether this one is. For $b_4$, a sphere $S^2$ of cheap drawings would certify $b_4\le t$, but we do not know whether one always exists, let alone a small one. Finally, $b_2$, $b_3$ and $b_4$ are NP-hard while $b_n$ is easy to compute, so the difficulty of computing $b_k$ changes somewhere along the spectrum, and we do not know where. Adding an isolated vertex raises $k$ and $n$ together, so it cannot carry hardness towards the top: already for $b_{n-1}$ we do not know whether it is hard or easy.

\section{Actually computing the spectrum}\label{sec:families}

In general, computing $b_k$ may be a hard problem, even with the finite model of Section~\ref{ssec:finite} at hand. There are two separate obstacles. The first is size: $\Gamma$ has $3^n-2^{n+1}+1$ elements. Although $b_n=B(G)$ is always easy to compute, already $b_2=b(G)$ is NP-hard~\cite{AD24}, and so are $b_3$ and $b_4$ (Section~\ref{ssec:hardness}). The second is topological: at each value of $f$ on $\Gc$ we must decide the index of a finite complex. This is elementary for the first two values of the index, $0$ (the complex is nonempty) and $1$ (some connected component contains a drawing together with its upside-down copy), which give $b_2$ and $b_3$. For $n\ge5$, the values $b_4,\dots,b_{n-1}$ require larger values of the index, and that is a question in its own right.

In this section we compute the spectrum exactly in two situations where these obstacles can be avoided: graphs with at most four vertices, where no value lies in between, and families with enough symmetry to suggest the right spheres and test maps.

\subsection{Very small graphs}\label{ssec:small}

Table~\ref{tab:small} imitates Table~1.1 of Brouwer and Haemers~\cite{BH12}, with all the graphs on $n=2,3,4$ vertices. For each of them it gives, for $k=2,\dots,n$, the eigenvalues $\lambda_k$ of the Laplacian matrix (as in~\cite{BH12}, $\alpha=2+\sqrt2$), our values $b_k$, and the values $c_k$ of the \emph{uncentered spectrum}, the min--max values of the unnormalized $1$-Laplacian. We omit $\lambda_1=c_1=0$, and with it the graph $K_1$. The values $c_k$ are those of Chang~\cite{Cha16}, but with the unweighted normalization used in this paper: $c_k$ is the least price of a closed symmetric set $\X$ of drawings with $\|\x\|_1=1$, not necessarily centered, and $\ind(\X)\ge k-1$. All values were computed exactly, by a short program that is available with this paper.

\begin{table}[ht]
\centering
\renewcommand{\arraystretch}{1.12}
\setlength{\tabcolsep}{9pt}
\begin{tabular}{c c c c}
\toprule
 Picture & $\lambda_k$ & $b_k$ & $c_k$ \\
\midrule
\begin{tikzpicture}[baseline={([yshift=-0.55ex]current bounding box.center)},x=3mm,y=3mm]\path (-0.1,-0.1) rectangle (1.1,1.1);\draw[line width=0.15mm] (0,0.5) -- (1,0.5);\fill (0,0.5) circle (0.45mm);\fill (1,0.5) circle (0.45mm);\end{tikzpicture} & $2$ & $1$ & $1$ \\
\begin{tikzpicture}[baseline={([yshift=-0.55ex]current bounding box.center)},x=3mm,y=3mm]\path (-0.1,-0.1) rectangle (1.1,1.1);\fill (0,0.5) circle (0.45mm);\fill (1,0.5) circle (0.45mm);\end{tikzpicture} & $0$ & $0$ & $0$ \\
\midrule
\begin{tikzpicture}[baseline={([yshift=-0.55ex]current bounding box.center)},x=3mm,y=3mm]\path (-0.1,-0.1) rectangle (1.1,1.1);\draw[line width=0.15mm] (0,0) -- (1,0);\draw[line width=0.15mm] (1,0) -- (0.5,0.87);\draw[line width=0.15mm] (0,0) -- (0.5,0.87);\fill (0,0) circle (0.45mm);\fill (1,0) circle (0.45mm);\fill (0.5,0.87) circle (0.45mm);\end{tikzpicture} & $3,\ 3$ & $\tfrac{3}{2},\ 2$ & $2,\ 2$ \\
\begin{tikzpicture}[baseline={([yshift=-0.55ex]current bounding box.center)},x=3mm,y=3mm]\path (-0.1,-0.1) rectangle (1.1,1.1);\draw[line width=0.15mm] (0,0) -- (1,0);\draw[line width=0.15mm] (1,0) -- (0.5,0.87);\fill (0,0) circle (0.45mm);\fill (1,0) circle (0.45mm);\fill (0.5,0.87) circle (0.45mm);\end{tikzpicture} & $1,\ 3$ & $\tfrac{3}{4},\ \tfrac{3}{2}$ & $1,\ 2$ \\
\begin{tikzpicture}[baseline={([yshift=-0.55ex]current bounding box.center)},x=3mm,y=3mm]\path (-0.1,-0.1) rectangle (1.1,1.1);\draw[line width=0.15mm] (0,0) -- (1,0);\fill (0,0) circle (0.45mm);\fill (1,0) circle (0.45mm);\fill (0.5,0.87) circle (0.45mm);\end{tikzpicture} & $0,\ 2$ & $0,\ 1$ & $0,\ 1$ \\
\begin{tikzpicture}[baseline={([yshift=-0.55ex]current bounding box.center)},x=3mm,y=3mm]\path (-0.1,-0.1) rectangle (1.1,1.1);\fill (0,0) circle (0.45mm);\fill (1,0) circle (0.45mm);\fill (0.5,0.87) circle (0.45mm);\end{tikzpicture} & $0,\ 0$ & $0,\ 0$ & $0,\ 0$ \\
\midrule
\begin{tikzpicture}[baseline={([yshift=-0.55ex]current bounding box.center)},x=3mm,y=3mm]\path (-0.1,-0.1) rectangle (1.1,1.1);\draw[line width=0.15mm] (0,0) -- (1,0);\draw[line width=0.15mm] (1,0) -- (1,1);\draw[line width=0.15mm] (1,1) -- (0,1);\draw[line width=0.15mm] (0,1) -- (0,0);\draw[line width=0.15mm] (0,0) -- (1,1);\draw[line width=0.15mm] (1,0) -- (0,1);\fill (0,0) circle (0.45mm);\fill (1,0) circle (0.45mm);\fill (1,1) circle (0.45mm);\fill (0,1) circle (0.45mm);\end{tikzpicture} & $4,\ 4,\ 4$ & $2,\ \tfrac{5}{2},\ 3$ & $2,\ 3,\ 3$ \\
\begin{tikzpicture}[baseline={([yshift=-0.55ex]current bounding box.center)},x=3mm,y=3mm]\path (-0.1,-0.1) rectangle (1.1,1.1);\draw[line width=0.15mm] (0,0) -- (1,0);\draw[line width=0.15mm] (1,0) -- (1,1);\draw[line width=0.15mm] (1,1) -- (0,1);\draw[line width=0.15mm] (0,1) -- (0,0);\draw[line width=0.15mm] (0,0) -- (1,1);\fill (0,0) circle (0.45mm);\fill (1,0) circle (0.45mm);\fill (1,1) circle (0.45mm);\fill (0,1) circle (0.45mm);\end{tikzpicture} & $2,\ 4,\ 4$ & $\tfrac{4}{3},\ 2,\ 3$ & $\tfrac{3}{2},\ 2,\ 3$ \\
\begin{tikzpicture}[baseline={([yshift=-0.55ex]current bounding box.center)},x=3mm,y=3mm]\path (-0.1,-0.1) rectangle (1.1,1.1);\draw[line width=0.15mm] (0,0) -- (1,0);\draw[line width=0.15mm] (1,0) -- (1,1);\draw[line width=0.15mm] (1,1) -- (0,1);\draw[line width=0.15mm] (0,1) -- (0,0);\fill (0,0) circle (0.45mm);\fill (1,0) circle (0.45mm);\fill (1,1) circle (0.45mm);\fill (0,1) circle (0.45mm);\end{tikzpicture} & $2,\ 2,\ 4$ & $1,\ \tfrac{3}{2},\ 2$ & $1,\ 2,\ 2$ \\
\begin{tikzpicture}[baseline={([yshift=-0.55ex]current bounding box.center)},x=3mm,y=3mm]\path (-0.1,-0.1) rectangle (1.1,1.1);\draw[line width=0.15mm] (0,0) -- (1,0);\draw[line width=0.15mm] (1,0) -- (1,1);\draw[line width=0.15mm] (0,0) -- (1,1);\draw[line width=0.15mm] (1,1) -- (0,1);\fill (0,0) circle (0.45mm);\fill (1,0) circle (0.45mm);\fill (1,1) circle (0.45mm);\fill (0,1) circle (0.45mm);\end{tikzpicture} & $1,\ 3,\ 4$ & $\tfrac{2}{3},\ \tfrac{7}{4},\ \tfrac{5}{2}$ & $1,\ 2,\ 3$ \\
\begin{tikzpicture}[baseline={([yshift=-0.55ex]current bounding box.center)},x=3mm,y=3mm]\path (-0.1,-0.1) rectangle (1.1,1.1);\draw[line width=0.15mm] (0,0) -- (1,0);\draw[line width=0.15mm] (0,0) -- (1,1);\draw[line width=0.15mm] (0,0) -- (0,1);\fill (0,0) circle (0.45mm);\fill (1,0) circle (0.45mm);\fill (1,1) circle (0.45mm);\fill (0,1) circle (0.45mm);\end{tikzpicture} & $1,\ 1,\ 4$ & $\tfrac{2}{3},\ 1,\ 2$ & $1,\ 1,\ 3$ \\
\begin{tikzpicture}[baseline={([yshift=-0.55ex]current bounding box.center)},x=3mm,y=3mm]\path (-0.1,-0.1) rectangle (1.1,1.1);\draw[line width=0.15mm] (0,0) -- (1,0);\draw[line width=0.15mm] (1,0) -- (1,1);\draw[line width=0.15mm] (1,1) -- (0,1);\fill (0,0) circle (0.45mm);\fill (1,0) circle (0.45mm);\fill (1,1) circle (0.45mm);\fill (0,1) circle (0.45mm);\end{tikzpicture} & $4-\alpha,\ 2,\ \alpha$ & $\tfrac{1}{2},\ 1,\ 2$ & $\tfrac{1}{2},\ 1,\ 2$ \\
\begin{tikzpicture}[baseline={([yshift=-0.55ex]current bounding box.center)},x=3mm,y=3mm]\path (-0.1,-0.1) rectangle (1.1,1.1);\draw[line width=0.15mm] (0,0) -- (1,0);\draw[line width=0.15mm] (1,0) -- (1,1);\draw[line width=0.15mm] (0,0) -- (1,1);\fill (0,0) circle (0.45mm);\fill (1,0) circle (0.45mm);\fill (1,1) circle (0.45mm);\fill (0,1) circle (0.45mm);\end{tikzpicture} & $0,\ 3,\ 3$ & $0,\ \tfrac{3}{2},\ 2$ & $0,\ 2,\ 2$ \\
\begin{tikzpicture}[baseline={([yshift=-0.55ex]current bounding box.center)},x=3mm,y=3mm]\path (-0.1,-0.1) rectangle (1.1,1.1);\draw[line width=0.15mm] (0,0) -- (1,0);\draw[line width=0.15mm] (1,0) -- (1,1);\fill (0,0) circle (0.45mm);\fill (1,0) circle (0.45mm);\fill (1,1) circle (0.45mm);\fill (0,1) circle (0.45mm);\end{tikzpicture} & $0,\ 1,\ 3$ & $0,\ \tfrac{3}{4},\ \tfrac{3}{2}$ & $0,\ 1,\ 2$ \\
\begin{tikzpicture}[baseline={([yshift=-0.55ex]current bounding box.center)},x=3mm,y=3mm]\path (-0.1,-0.1) rectangle (1.1,1.1);\draw[line width=0.15mm] (0,0) -- (1,0);\draw[line width=0.15mm] (1,1) -- (0,1);\fill (0,0) circle (0.45mm);\fill (1,0) circle (0.45mm);\fill (1,1) circle (0.45mm);\fill (0,1) circle (0.45mm);\end{tikzpicture} & $0,\ 2,\ 2$ & $0,\ 1,\ 1$ & $0,\ 1,\ 1$ \\
\begin{tikzpicture}[baseline={([yshift=-0.55ex]current bounding box.center)},x=3mm,y=3mm]\path (-0.1,-0.1) rectangle (1.1,1.1);\draw[line width=0.15mm] (0,0) -- (1,0);\fill (0,0) circle (0.45mm);\fill (1,0) circle (0.45mm);\fill (1,1) circle (0.45mm);\fill (0,1) circle (0.45mm);\end{tikzpicture} & $0,\ 0,\ 2$ & $0,\ 0,\ 1$ & $0,\ 0,\ 1$ \\
\begin{tikzpicture}[baseline={([yshift=-0.55ex]current bounding box.center)},x=3mm,y=3mm]\path (-0.1,-0.1) rectangle (1.1,1.1);\fill (0,0) circle (0.45mm);\fill (1,0) circle (0.45mm);\fill (1,1) circle (0.45mm);\fill (0,1) circle (0.45mm);\end{tikzpicture} & $0,\ 0,\ 0$ & $0,\ 0,\ 0$ & $0,\ 0,\ 0$ \\
\bottomrule
\end{tabular}
\caption{Spectra of very small graphs}
  \label{tab:small}
\end{table}

Two features of Table~\ref{tab:small} are worth noting. First, the number of zeros among $b_2,\dots,b_n$ is the number of connected components of $G$ minus one, as for the Laplacian (Proposition~\ref{prop:zeros}). Second, in all these examples, adding an isolated vertex puts a $0$ in front of the $\ell_1$ spectrum and leaves the rest unchanged: compare $K_2$, $K_2+K_1$ and $K_2+2K_1$, or $P_3$ and $P_3+K_1$, or $K_3$ and $K_3+K_1$. This is the shift of Section~\ref{ssec:hardness}, whose first two steps we proved there for every graph.

\begin{proposition}\label{prop:zeros}
If $G$ has $m$ connected components, then $b_2=\dots=b_m=0$, and $b_{m+1}>0$ if $m<n$.
\end{proposition}

\begin{proof}
A drawing costs $0$ exactly when it is constant on each component. These drawings form the intersection of $\F$ with a linear subspace of $\Hc$ of dimension $m-1$, so by Section~\ref{ssec:index} its index is $m-2$. It is admissible for $b_k$ with price $0$ for every $k\le m$. It is also the whole sublevel set $\F_{\le0}$, so if $m<n$, by Proposition~\ref{prop:sublevel} no admissible set for $b_{m+1}$ has price $0$, and $b_{m+1}>0$ since the minimum is attained (Theorem~\ref{thm:finite}).
\end{proof}

\subsection{Complete graphs and stars}\label{ssec:kn-stars}

For complete graphs and stars, the symmetry of the graph points to the right spheres and test maps, and we can compute the whole spectrum.

For the complete graph $K_n$, the cost of a drawing is controlled by the number $z(\x)$ of its vertices at height $0$.

\begin{lemma}\label{lem:Kn}
For $G=K_n$ and every $\x\in\F$, $f(\x)\ge\frac12\bigl(n+z(\x)\bigr)$, with equality if $\x$ is a two-level drawing.
\end{lemma}

\begin{proof}
Let $P$, $N$ and $Z$ be the sets of vertices at positive, negative and zero height, so that $\sum_{u\in P}x_u=\sum_{v\in N}|x_v|=\frac12$. An edge $uv$ with $u\in P$ and $v\in N$ has length $x_u+|x_v|$, an edge with $u\in P$ and $v\in Z$ has length $x_u$, and an edge with $u\in Z$ and $v\in N$ has length $|x_v|$. Summing over these edges only,
\[
  f(\x)\ \ge\ \tfrac12|N|+\tfrac12|P|+\tfrac12|Z|+\tfrac12|Z|\ =\ \tfrac12\bigl(n+|Z|\bigr)\ =\ \tfrac12\bigl(n+z(\x)\bigr).
\]
The remaining edges join two vertices of $P$ or two vertices of $N$, so in a two-level drawing they have length $0$, and we have equality.
\end{proof}

In particular $f(P,N)=n-\frac12(|P|+|N|)$, so for $K_n$ the cost of a two-level drawing is completely characterized by how many vertices it leaves at $0$.

\begin{theorem}\label{thm:Kn}
The complete graph $K_n$ has $b_k(K_n)=\frac12(n+k-2)$ for $k=2,\dots,n$.
\end{theorem}

\begin{proof}
Let $t=\frac12(n+k-2)$. For the lower bound, the map $\varphi(\x)=(x_1,\dots,x_{k-2})$ from $\F$ to $\R^{k-2}$ is odd, and its zeros have at least $k-2$ vertices at height $0$, so by Lemma~\ref{lem:Kn} they cost at least $t$. Lemma~\ref{lem:lower} gives $b_k\ge t$.

For the upper bound, take a linear subspace $L\subset\Hc$ of dimension $k-1$ in which no nonzero drawing has $k-1$ vertices at height $0$. It exists: for each set $S$ of $k-1$ vertices, the drawings of $\Hc$ that vanish on $S$ form a subspace of dimension $n-k$, and a generic subspace of dimension $k-1$ meets each of these finitely many subspaces only at $\bm 0$. As discussed in Section~\ref{ssec:index}, $\F\cap L$ is topologically a sphere $S^{k-2}$: $\x\mapsto\x/\|\x\|_2$ maps it $\mathbf{Z}_2$-homeomorphically onto the unit sphere of $L$. A drawing $\x\in\F\cap L$ has at most $k-2$ vertices at height $0$, so it lies in the relative interior of a face $F_{P,N}$ with $|P|+|N|\ge n-k+2$, whose barycenter $\bm g_{P,N}$ costs at most $t$ by Lemma~\ref{lem:Kn}. The simplices of $\sd\F$ inside $F_{P,N}$ cover it, so $\x$ lies in one of them, spanned by barycenters of faces of $F_{P,N}$, and its weight on $\bm g_{P,N}$ is positive, since otherwise $\x$ would lie in a proper face of $F_{P,N}$. So $\bm g_{P,N}$ is cheap and $\x\in U_t$. Thus $\F\cap L\subset U_t$, and composing $\rho$ with the inverse of that map gives a $\mathbf{Z}_2$-map $S^{k-2}\to|\Delta(\Gamma_{\le t})|\subset\F_{\le t}$. Lemma~\ref{lem:upper} gives $b_k\le t$.
\end{proof}

So where the Laplacian spectrum of $K_n$ is flat, $\lambda_2=\dots=\lambda_n=n$, the centered $\ell_1$ spectrum is an arithmetic progression of step $\frac12$: each new dimension of the admissible sets forces one more vertex to height~$0$. For the star $K_{1,n-1}$, a single vertex does all the work: the center.

\begin{theorem}\label{thm:star}
For the star $K_{1,n-1}$ with $n\ge4$,
\[
  b_2=\frac{n}{2(n-1)},\qquad b_3=\dots=b_{n-1}=1,\qquad b_n=\frac n2.
\]
\end{theorem}

\begin{proof}
Let $c$ be the center. A set $S$ of vertices has $\xi(S)=1$ if $c\notin S$, since every vertex of $S$ is then a leaf whose edge leaves $S$, and $\xi(S)=(n-|S|)/|S|$ if $c\in S$. At most one of $P$ and $N$ contains $c$, so $f(P,N)=1$ if neither does, and $f(P,N)=\frac12\bigl(1+\frac{n-s}{s}\bigr)=\frac n{2s}$ if one of them, of size $s$, contains $c$. The least and the largest of these values are $b_2$ and $b_n$, namely $\frac{n}{2(n-1)}$ at $s=n-1$ and $\frac n2$ at $s=1$.

If $x_c=0$, every edge has the length $|x_v|$ of its leaf $v$, so $f(\x)=\|\x\|_1=1$. So the zeros of the odd map $\x\mapsto x_c$ all cost $1$, and Lemma~\ref{lem:lower} gives $b_3\ge1$. On the other hand, the drawings with $x_c=0$ form $\F\cap L$ for the subspace $L=\{\x\in\Hc:x_c=0\}$ of dimension $n-2$. As discussed in Section~\ref{ssec:index}, this set is topologically a sphere $S^{n-3}$, and its drawings all cost $1$, so Lemma~\ref{lem:upper} gives $b_{n-1}\le1$. Since the spectrum is nondecreasing, $b_3=\dots=b_{n-1}=1$.
\end{proof}

The Laplacian spectrum of the star is $1$, repeated $n-2$ times, followed by $n$. In the $\ell_1$ spectrum the plateau at $1$ is one value shorter: the first value $b_2$ falls below it.

\subsection{Cycles}\label{ssec:cycles}

For the cycle $C_n$, with vertices $1,\dots,n$ in cyclic order, we recall the first value and compute the second, through a flip similar to the rotation of the opening, now with $n$ vertices.

A proper nonempty set $S$ of vertices of $C_n$ has at least two edges leaving it, so $\xi(S)\ge2/|S|$, with equality exactly when $S$ is an arc. Hence
\begin{equation}\label{eq:arcs}
  f(P,N)\ \ge\ \frac1{|P|}+\frac1{|N|},
\end{equation}
with equality when $P$ and $N$ are arcs. The least of these values is attained by two complementary arcs of sizes $\lfloor n/2\rfloor$ and $\lceil n/2\rceil$, so
\[
  b_2(C_n)=\frac1{\lfloor n/2\rfloor}+\frac1{\lceil n/2\rceil},
\]
as computed in~\cite[Example~5]{AD24}.

\begin{theorem}\label{thm:cycle-b3}
For $n\ge4$, $b_3(C_n)=b_2(C_{n-1})$.
\end{theorem}

\begin{proof}
For the lower bound, let $\x\in\F$ with $x_n=0$. Removing the vertex $n$ and joining $n-1$ to $1$ gives a cycle $C_{n-1}$, and $\x$ restricted to it is a centered drawing of spread one. Since $|x_{n-1}-x_1|\le|x_{n-1}-x_n|+|x_n-x_1|$, its cost in $C_{n-1}$ is at most its cost in $C_n$, so $f(\x)\ge b_2(C_{n-1})$. Thus the zeros of the odd map $\x\mapsto x_n$ all cost at least $b_2(C_{n-1})$, and Lemma~\ref{lem:lower} gives $b_3(C_n)\ge b_2(C_{n-1})$.

For the upper bound we rotate, as in the opening. Start from two complementary arcs $P$ and $N$, with $|P|=\lfloor n/2\rfloor$ and $|N|=\lceil n/2\rceil$, and slide them around the cycle one vertex at a time: the vertex of $N$ just after $P$ climbs to height $0$ and up into $P$, and then the first vertex of $P$ descends through $0$ into $N$. Each move goes between two-level drawings whose pairs are comparable in $\Gamma$, so by Lemma~\ref{lem:linear} the cost along the way is at most the largest cost at them. All of them are pairs of arcs, and by \eqref{eq:arcs} the most expensive ones are those with a vertex at height $0$, with arcs of sizes $\lfloor n/2\rfloor$ and $\lceil n/2\rceil-1$. They cost exactly $b_2(C_{n-1})$. For even $n$, after $n/2$ slides the arcs reach $(N,P)$. For odd $n$ the sizes must be swapped too, which a slide never does: after $\lfloor n/2\rfloor$ slides we do only the first half of the next one, letting the vertex of $N$ just after $P$ climb into $P$, and stop there. In both cases we reach $(N,P)$, and this is a flip of price $b_2(C_{n-1})$.
\end{proof}

For $n=4$ this is the flip of Figure~\ref{fig:C4_flip}. As with an isolated vertex in Section~\ref{ssec:hardness}, the third value of $C_n$ is the second value of a graph with one vertex less: a flip has to cross the hyperplane $x_n=0$, and there the vertex $n$ can be removed at no cost. The values between $b_3$ and $b_n(C_n)=B(C_n)=2$~\cite{FHHHS26} remain open; they need the index of larger complexes.

\section{Comparison with the uncentered spectrum}\label{sec:comparison}

Our drawings are centered before they are measured: the min--max of Definition~\ref{def:spectrum} runs over subsets of $\F$, inside the hyperplane $\Hc$. The min--max values of the $1$-Laplacian studied by Chang~\cite{Cha16} come from the same min--max without centering. With the unweighted normalization of this paper, as in Section~\ref{ssec:small}, they form the uncentered spectrum, the min--max values of the unnormalized $1$-Laplacian,\label{nt:ck}
\[
  c_k(G)\coloneqq\inf_{\X}\ \max_{\x\in\X}f(\x),\qquad k=1,\dots,n,
\]
where $\X$ ranges over closed symmetric sets $\X\subset\crossp^{n-1}$ with $\ind(\X)\ge k-1$. Chang normalizes by $\sum_v d_v|x_v|=1$, where $d_v$ is the degree of $v$, and requires genus at least $k$, which is equivalent to $\ind(\X)\ge k-1$, since the genus is $\ind+1$; we drop the degree weights, as Borba, Richter and Schwerdtfeger do~\cite{BRS17}, so that both spectra are measured on the same sphere. The constant drawings $\pm\frac1n\one_V$ cost $0$, so $c_1=0$, matching $\lambda_1=0$; our spectrum has no entry for these drawings.

The two settings differ in where the centering appears. For the Laplacian, every eigenvector with a nonzero eigenvalue is orthogonal to $\one_V$, so it comes out centered: the mean of its coordinates is $0$. For the $1$-Laplacian the same happens with the median in place of the mean: every eigenvector with a nonzero eigenvalue has $0$ as a median of its coordinates, by the argument of~\cite[Thm.~2.6]{Cha16} without the degree weights. We instead impose centering at the mean from the start, as Andrade and Dahl do (Section~\ref{ssec:related}).

On the combinatorial side the two settings are close. Both the poset $\Gamma$ and the complexes $|\Delta(\Gamma_{\le t})|$ of Theorem~\ref{thm:finite} have uncentered counterparts, with degree weights, in the work of Zhang: allowing one of $P$ and $N$ to be empty turns $\Gamma$ into the poset of pairs used for Chang's values, and the complexes $|\Delta(\Gamma_{\le t})|$ into the subcomplexes of its order complex induced by the cheap pairs \cite[Sec.~2.3, Claim~3.7 and Remark~3.1]{Zha25}. The extra pairs are the sign patterns of nonnegative and nonpositive drawings, which centering rules out. There the complex is given directly, as a triangulation of the boundary of the cube $[-1,1]^V$ with vertices $\one_P-\one_N$. Here it is the barycentric subdivision of $\F$, and its vertices are the two-level drawings, whose heights $1/(2|P|)$ and $-1/(2|N|)$ depend on the two parts separately. This is what makes the cost $f(P,N)=\frac12\bigl(\xi(P)+\xi(N)\bigr)$ an average of two cut ratios rather than a single one.

As for the values themselves, the two spectra interlace, because cutting a set by an odd equation costs at most one dimension of index.

\begin{lemma}\label{lem:slice}
Let $\X\subset\crossp^{n-1}$ be closed and symmetric, and let $s\colon\X\to\R$ be continuous and odd. Then $Z=\{\x\in\X:s(\x)=0\}$ satisfies $\ind(Z)\ge\ind(\X)-1$.
\end{lemma}

\begin{proof}
It suffices to show that a $\mathbf{Z}_2$-map $\varphi\colon Z\to S^m$ gives a $\mathbf{Z}_2$-map $\X\to S^{m+1}$. Since $Z$ is closed in $\X$, the Tietze extension theorem, applied to each coordinate, extends $\varphi$ to a continuous map $\psi\colon\X\to\R^{m+1}$, and $\Phi(\x)=\frac12\bigl(\psi(\x)-\psi(-\x)\bigr)$ is odd and still equal to $\varphi$ on $Z$. The map $\x\mapsto\bigl(\Phi(\x),s(\x)\bigr)$ is odd and has no zeros on $\X$: where $s(\x)=0$, we have $\x\in Z$ and $\Phi(\x)=\varphi(\x)\ne\bm 0$. Normalizing it gives a $\mathbf{Z}_2$-map $\X\to S^{m+1}$. (If $Z=\varnothing$, read $m=-1$: then $s$ alone has no zeros, and $\x\mapsto s(\x)/|s(\x)|$ is a $\mathbf{Z}_2$-map $\X\to S^0$.)
\end{proof}

\begin{theorem}\label{thm:interlace}
For every graph $G$ and $k=2,\dots,n$,
\[
  c_{k-1}(G)\ \le\ b_k(G)\ \le\ c_k(G).
\]
\end{theorem}

\begin{proof}
A set admissible for $b_k$ is a closed symmetric subset of $\F\subset\crossp^{n-1}$ of index at least $k-2$, so its price is at least $c_{k-1}$. This gives the first inequality. For the second, let $\X\subset\crossp^{n-1}$ be closed and symmetric with $\ind(\X)\ge k-1$. By Lemma~\ref{lem:slice} with $s(\x)=\sum_vx_v$, the set $\X\cap\Hc$ has index at least $k-2$. It is a closed symmetric subset of $\F$, so it is admissible for $b_k$, and its price is at most that of $\X$. Hence $b_k$ is at most the price of $\X$, and taking the infimum over $\X$ gives $b_k\le c_k$.
\end{proof}

This is the analogue of the simplest case of Cauchy interlacing \cite{HJ13,BH12}, in which a quadratic form is restricted to a hyperplane, losing one dimension. For the Laplacian, the hyperplane $\Hc$ is orthogonal to the eigenvector $\one_V$, so restricting the min--max to $\Hc$ only removes $\lambda_1=0$ and moves nothing else. In the $\ell_1$ setting centering does move the values, and both inequalities of Theorem~\ref{thm:interlace} can be strict: for $P_3$, $c_2=1<b_3=\frac32<c_3=2$. Each can also be an equality: for $K_3$, $c_2=b_3=2$, and for $P_4$, $b_k=c_k$ for $k=2,3,4$ (Table~\ref{tab:small}).

\appendix

\section{Notation}\label{app:notation}

For reference, we collect the notation used throughout the paper, each symbol with the page where it is formally defined.

\begin{center}\small
\renewcommand{\arraystretch}{1.05}
\begin{tabular}{@{}l p{10cm} l@{}}
\toprule
Symbol & Meaning & Page\\
\midrule
$G=(V,E)$, $n$ & the graph, and its number of vertices $n=|V|\ge2$ & \pageref{nt:G}\\
$\x\in\R^V$ & a drawing: $x_v$ is the height of the vertex $v$ & \pageref{nt:drawing}\\
$f(\x)$ & the cost of a drawing, $\sum_{uv\in E}|x_u-x_v|$ & \pageref{nt:cost}\\
$\Hc$ & the hyperplane of centered drawings, $\sum_v x_v=0$ & \pageref{nt:H}\\
$\F$ & the feasible set: centered drawings of spread $\|\x\|_1=1$ & \pageref{nt:F}\\
$b(G)$, $B(G)$ & the least and the largest cost on $\F$ & \pageref{nt:bB}\\
$\crossp^{n-1}$ & the cross-polytope shell: all drawings of spread one & \pageref{nt:crossp}\\
$\sigma_S$, $\sigma$ & the simplex $\conv\{\bm e_v:v\in S\}$, and $\sigma=\sigma_V$ & \pageref{nt:sigma}\\
$(P,N)\in\Gamma$ & an ordered quasi-bipartition of $V$, in the poset of all of them & \pageref{nt:PN}\\
$F_{P,N}$ & the face $\frac12(\sigma_P-\sigma_N)$ of $\F$ & \pageref{nt:face}\\
$\bm g_{P,N}\in\Gc$ & a two-level drawing, the barycenter of $F_{P,N}$ & \pageref{nt:g}\\
$\one_S$ & the indicator vector of $S\subset V$ & \pageref{nt:one}\\
$\delta(S)$, $\xi(S)$ & the cut of $S$, and the cut ratio $|\delta(S)|/|S|$ & \pageref{nt:cut}\\
$f(P,N)$ & the cost of $\bm g_{P,N}$, namely $\frac12\bigl(\xi(P)+\xi(N)\bigr)$ & \pageref{nt:fPN}\\
$\sd\F$ & the barycentric subdivision of $\F$ & \pageref{nt:sd}\\
$\Delta(\Gamma')$, $|\Delta(\Gamma')|$ & the order complex of $\Gamma'\subset\Gamma$, and its realization in $\F$ & \pageref{nt:Delta}\\
$\ind(X)$ & the $\mathbf{Z}_2$-index of a symmetric set $X$ & \pageref{nt:ind}\\
$S^d$ & the unit sphere of $\R^{d+1}$, with $S^{-1}=\varnothing$ & \pageref{nt:sphere}\\
$b_k$ & the $k$-th value of the centered $\ell_1$ spectrum, $k=2,\dots,n$ & \pageref{def:spectrum}\\
$\F_{\le t}$ & the sublevel set: drawings of $\F$ of cost at most $t$ & \pageref{nt:sublevel}\\
$\Gamma_{\le t}$ & the pairs $(P,N)$ with $f(P,N)\le t$ & \pageref{nt:Gammat}\\
$c_k$ & the $k$-th value of the uncentered spectrum, $k=1,\dots,n$ & \pageref{nt:ck}\\
\bottomrule
\end{tabular}
\end{center}

\section*{Data and code availability} No data were generated or analyzed in this work, except the values in Table~\ref{tab:small}. They were computed with exact rational arithmetic by a short Rust program, which is publicly available with this paper.

\section*{Declaration of AI usage}

The author used Claude (Anthropic) in the research and writing of this paper, including the development and checking of arguments, the editing of the text, the literature search, and the verification code, and ChatGPT (OpenAI) to cross-check drafts. The author directed the research and the writing, checked all content, and takes full responsibility for it.

\bibliographystyle{plain}
\bibliography{refs}
\end{document}